\documentclass{article}
\usepackage{amsmath}
\usepackage{amssymb}
\usepackage{amsthm}
\usepackage{dsfont}
\usepackage{lineno}
\usepackage{subfigure}
\usepackage{graphicx}
\usepackage{multirow}
\usepackage{color}
\usepackage{xspace}
\usepackage{pdfsync}
\usepackage{hyperref} 
\usepackage{algorithmicx}
\usepackage{algpseudocode}
\usepackage{algorithm}
\usepackage{mathtools}
\usepackage{enumitem}
\usepackage{comment}
\graphicspath{{Figures/}}

\theoremstyle{plain} % Bold title, italic body
\newtheorem{theorem}{Theorem}[section] % Number by section
\newtheorem{lemma}[theorem]{Lemma} % Shares the same counter as theorem
\newtheorem{corollary}[theorem]{Corollary}
\newtheorem{proposition}[theorem]{Proposition}

\theoremstyle{definition} % Bold title, upright body
\newtheorem{definition}{Definition}[section]

\theoremstyle{remark} % Italic title, upright body
\newtheorem*{remark}{Remark} % Asterisk means unnumbered

\theoremstyle{hypothesis} % Italic title, upright body
\newtheorem{hypothesis}{Hypothesis}

\title{Convergence Framework for Monotone Discretizations of Prescribed Jacobian Equations on Unbounded Subsets of Euclidean Space}

\date{}
\author{Axel G. R. Turnquist}
\begin{document}
\maketitle

\tableofcontents

\begin{abstract}
We propose a framework for computing, using monotone finite-difference schemes, the viscosity solution of a wide variety of structurally related fully nonlinear elliptic partial differential equations including the Monge-Amp\`{e}re equation, generalized Monge-Amp\`{e}re equation and prescribed Jacobian equation, also known as generated Jacobian equations, posed on possibly unbounded subsets of Euclidean space and coupled with a second boundary condition. Viscosity solutions of such prescribed Jacobian equations have applications including optimal transport and its various applications, statistical sampling, freeform optics, and economics matching and hedonistic pricing problems. The proposed monotone schemes possess a control on local equicontinuity of the discrete solution, which can be sufficient control to guarantee convergence to a unique viscosity solution of such second boundary value problems under some assumptions on the problem. In addition to providing the convergence framework, we motivate the ubiquity of locally Lipschitz solutions to such PDEs and provide explicit local Lipschitz bounds for such problems.
\end{abstract}

\section{Introduction}\label{sec:introduction}
In this manuscript, our goal is to construct a framework for designing provably convergent monotone finite-difference methods for solving a wide class of fully nonlinear elliptic partial differential equations (PDEs) on possibly unbounded subsets of Euclidean space. For the sake of our convergence framework, the natural notion of weak solutions for such PDEs are (continuous) viscosity solutions. Such solutions, in fact, will be semi-convex, which then immediately implies that they will be locally Lipschitz continuous.

The types of PDEs we address in this manuscript, presented in Section~\ref{sec:PDEs}, include the Monge-Amp\`{e}re equation, generalized Monge-Amp\`{e}re equation arising from an optimal transport problems, and prescribed Jacobian equations (PJEs), also known in the literature as generated Jacobian Equations (GJEs). Prescribed Jacobian equations include generalized Monge-Amp\`{e}re equations as a subcase, but the theory and applications for the latter is significantly more developed. In all cases, we will be imposing not the usual Dirichlet or Neumann boundary conditions, but rather ``transport boundary conditions" usually known as the second boundary conditions.

As expected, the difficulties in using finite-difference methods to solve such PDEs is not merely the usual difficulties arising from the topology of a finer and finer grid and the nonlinear PDEs encountered, but also arise from the challenge of cutting off the unbounded problem at a specified radius, introducing artificial boundary conditions, and assuring that one does not lose compactness as the radius goes to infinity. In order to accomplish this, for our framework it is essential that the discretization be (1) consistent, so it faithfully reproduces key elements of the PDE in the discrete topology, (2) monotone, which mimics the compactness properties of viscosity solutions, and (3) some kind of stability, which again prevents the solution from somehow running off to infinity and, again, losing compactness. Unfortunately, for solutions of such PDEs on unbounded subsets of Euclidean space, it is expected that the absolute value of the solution blows up to infinity as the radius goes to infinity. Therefore, a substitute for the usual $L^{\infty}$-stability required in the Barles-Souganidis framework, see~\cite{BSNum}, is required. We propose a local Lipschitz control to be built into the discretization, which accords with the \textit{a priori} local Lipschitz bounds of the solution of the PDE. This allows one to bypass the usual requirement that the underlying PDE requires a comparison principle and again appeal to local compactness via the Arzel\`{a}-Ascoli theorem to show that unique solutions of the monotone scheme will converge locally uniformly to the unique viscosity solution of the PDE, assuming that the viscosity solution is unique up to specifying a constant.

The PDEs considered in this manuscript have a convexity constraint and satisfy what is known as the second boundary condition, see Urbas~\cite{Urbas}. The approach taken in this manuscript will be to absorb these non-local constraints into a modified PDE operator via a maximum operator, see Section~\ref{sec:modified} for more details. It is then this modified PDE which we propose needs to be discretized in a consistent, monotone, and stable manner with, for example, finite differences, in order to utilize the convergence theorem presented in Section~\ref{sec:convergence}

As we will argue in this manuscript, solutions of the types of PDEs we consider here have explicit \textit{a priori} local Lipschitz bounds, which will be derived in Appendix~\ref{app:lipschitz}. Due to the fact that solutions of such PDEs will be either convex or semi-concave, such local Lipschitz bounds are equivalent to bounds on the gradient of the solution which apply almost everywhere. Thus, provided that \textit{a priori} local Lipschitz bounds are made explicit, we will be able to incorporate local Lipschitz bounds to control the discrete solution.

The class of PDEs we consider in this manuscript are all derived from the more fundamental Jacobian equation. Let $\Omega$ and $\Omega '$ be non-empty open subsets of $\mathbb{R}^n$.

Suppose we are given two Radon measures $\mu$ and $\nu$, supported on $\overline{\Omega}$ and $\overline{\Omega'}$. Let these measures are absolutely continuous with respect to the Lebesgue measure on $\mathbb{R}^n$, that is, they have density functions $f, g :\mathbb{R}^{n} \rightarrow \mathbb{R}$, respectively, that satisfy a mass-balance condition: $\int_{\mathbb{R}^n} f(x)dx = \int_{\mathbb{R}^n} g(y)dy \neq +\infty$. Note that, since $\mu$ and $\nu$ are absolutely continuous with respect to the Lebesgue measure on $\mathbb{R}^n$, that their supports necessarily have non-empty interior.

We seek a pushforward map $T:\mathbb{R}^n \rightarrow \mathbb{R}^n$ such that $\int_{A} f(x)dx = \int_{T^{-1}(A)} g(y)dy$, for every Borel set $A \subset \mathbb{R}^n$, where $T^{-1}(A) := \{x \in \mathbb{R}^n : T(x) \in A \}$. The notation for such a property is $T_{\#} \mu = \nu$. The existence of such pushforward maps is quite general, see Villani for a nice overview~\cite{villani2}. Some famous such maps are given by the Knothe map and optimal transport maps. In some cases the optimal transport map has nice regularity guarantees. In the case where the pushfoward map is sufficiently differentiable, it satisfies the Jacobian equation:
\begin{equation}\label{eq:jacobian}
f(x) = g(T(x)) \vert \det DT(x) \vert.
\end{equation}

The above discussion suggests that this equation, while fundamental, suffers from a severe non-uniqueness issue. Imposing additional constraints on the pushforward mapping $T$, for example those commonly used in optimal transport, will lead to uniqueness almost everywhere. In optimal transport, the mapping is supposed to also minimize a functional. This leads to extra structure on the pushforward map, namely that it is related to the gradient of a so-called ``potential function". Specifically, in the case of the quadratic optimal transport, the optimal mapping is equal to the gradient of a convex function, i.e. $T(x) = D u(x)$ almost everywhere on the support of $\mu$. In the more general case, the optimal mapping is the $c$-exponential map of the gradient of a $c$-concave function. In the case of Prescribed Jacobian equations, the optimal mapping is a $G$-exponential map of a $G$-concave function and its gradient. In all these cases, we see that the mapping $T$, which is controlled by the functions $f$ and $g$, in turn control the Lipschitz constant of the potential function, which solves the PDEs that we will be mostly interested in for this manuscript. We may expect that such potential functions are locally Lipschitz. In fact, in the quadratic cost case this is immediate, since convex functions are locally Lipschitz in the relative interior of their essential domains. In the case of $c$-concave or $G$-concave functions, provided some mild assumptions, they are semi-convex, which then implies that they are locally Lipschitz on the relative interior of their essential domains, as in the convex case.

The potential applications for solving such PDEs are quite varied. There are applications arising from optimal transport on unbounded domains, which has a wide variety of applications, see Section~\ref{sec:OTapplications}. In this manuscript, we pay particular attention to the following two applications, which highlight cases where we truly need the full generalization proffered by prescribed Jacobian equations:

\begin{enumerate}
\item A major application of generalized Monge-Amp\`{e}re equations and PJEs is freeform optics, see Section~\ref{sec:freeformoptics} for more detail. In the geometric optics regime, the goal is to have a source light intensity and a desired target light intensity. By constructing the shapes of reflectors and lenses and positioning them, one tries to obtain the desired target intensity. In some cases, the problem can be solved with a generalized Monge-Amp\`{e}re equation and in other cases one can solve the problem via a PJE.
\item Applications of generalized Monge-Amp\`{e}re PDEs and PJEs can also be found in stable matching in economics, where one is concerned with matching distributions of buyers and sellers while maximizing their respective utility functions, which are constrained by generating functions, see the manuscript by N\"{o}ldeke and Samuelson~\cite{stablematching} and the brief summary given in Section~\ref{sec:stablematching}.
\end{enumerate}

The numerical lineage we inherit in this line of work was initiated by the abstract definition of monotone schemes and the identification of hypotheses leading to stability under limits of ``discrete" solutions to viscosity solutions of fully elliptic nonlinear PDEs, done by Barles and Souganidis~\cite{BSNum}, which followed from a similar ``stability under limits" property of viscosity solutions, see Koike~\cite{koike} or Crandall, Ishii, and Lions~\cite{CIL}. The abstract definition of monotone schemes was made explicit for the case of finite-difference schemes by Oberman~\cite{ObermanSINUM}, and then followed a series of works designing provably convergent monotone finite-difference schemes for the Monge-Amp\`{e}re equation with Dirichlet boundary conditions and similar boundary value problems on compact subsets of Euclidean space, including Froese~\cite{FroeseTransport}, in which a scheme was proposed to solve the Monge-Amp\`{e}re equation with the second boundary condition. Following that work, there were the works of Hamfeldt~\cite{hamfeldt2} on solving the prescribed Gaussian curvature problem, which is an instance of a generalized Monge-Amp\`{e}re equation with Dirichlet boundary conditions. Then, a rigorous foundation was established for the Monge-Amp\`{e}re equation with second boundary condition in Hamfeldt~\cite{HamfeldtBVP2}. Further studies on generalized Monge-Amp\`{e}re equations on the sphere were done by Hamfeldt and Turnquist~\cite{HT_OTonSphere} and~\cite{HT_OTonSphere2}. In these works and in Hamfeldt and Lesniewski~\cite{HL_LagrangianGraphs} a Lipschitz control was identified as sufficient to establish enough stability to prove convergence of monotone schemes. In Turnquist~\cite{pointwise}, we proposed that solving the Monge-Amp\`{e}re equation from a compact source domain to set to an unbounded target domain can be well-approximated in many cases by cutting off the problem at a fixed large enough radius and then applying the numerical methods of Hamfeldt~\cite{HamfeldtBVP2}.

Many works for solving the generalized Monge-Amp\`{e}re equation also arise in moving mesh methods, see Budd, Cullen, and Walsh~\cite{budd2}, Weller, et al.~\cite{Weller_OTonSphere} and Turnquist~\cite{Turnquist}. Other numerical work on solving prescribed Jacobian equations is often found in the field of numerical geometric optics. These include direct PDE solvers, optimization algorithms, and ray-mapping techniques and are usually catered to specific optics problems. Section 5.5 of Romijn~\cite{romijnthesis} provides a table which summarizes the abundant numerical contributions to many instances of simple freeform optics problems that lead to prescribed Jacobian equation formulations. We highlight the cases where the formulation is truly a prescribed Jacobian equation in Euclidean space. Some direct solver methods include Romijn et al.~\cite{romijnleastsquares} and B\"{o}sel and Gross~\cite{boselgrosssingle} for the parallel to near-field reflector system and Oliker~\cite{oliker117}, Oliker, Rubinstein, and Wolansky~\cite{Oliker_SQM}, B\"{o}sel and Gross~\cite{boselgrosssingle} and Desnijder, Hanselaer, and Meuret~\cite{Desnijder_raymapping} for the parallel to near-field lens system. Works that directly consider prescribed Jacobian equations include Abedin and Guti\'{e}rrez~\cite{abedingutierrez} and, more recently, Gallou\"{e}t, M\'{e}rigot and Thibert~\cite{GMT}.

In Section~\ref{sec:PDEs}, we introduce the four types of PDEs we will be considering in this manuscript: (1) the Monge-Amp\`{e}re equation arising from optimal transport with a quadratic cost function, (2) generalized Monge-Amp\`{e}re equation arising from optimal transport with more general cost functions, and (3) PJEs and discuss the weak interpretation of the second boundary condition and three relevant notions of weak solutions for such PDEs: Brenier, Alexandrov, and viscosity solutions. In Section~\ref{sec:applications}, we outline various applications of optimal transport, then explain in more detail applications freeform optics and stable matching of agents in economic problems. In Section~\ref{sec:modified}, we show how to modify the PDE with a maximum operator to incorporate the nonlocal constraints, impose local Lipschitz control, and prove the equivalence of viscosity solutions in various situations with various assumptions where the target domain is bounded. In Section~\ref{sec:discretization}, we show how to set up a monotone discretization of the PDE. In Section~\ref{sec:convergence} we identify necessary conditions to show how the Arzel\`{a}-Ascoli theorem can be used to get local uniform convergence to a viscosity solution of the underlying PDE even in unbounded domains. In Section~\ref{sec:conclusion} we outline the contributions and innovations of the manuscript. In Appendix~\ref{app:lipschitz}, we show how to derive explicit locally Lipschitz bounds for solutions of many of the PDEs considered in this manuscript.

\section{Introduction of PDEs}\label{sec:PDEs}
In this section, we introduce three types of PDEs: Monge-Amp\`{e}re equations, generalized Monge-Amp\`{e}re equations, and prescribed Jacobian equations. The most general class is PJEs, of which the generalized Monge-Amp\`{e}re PDEs we present here are a subcase. We first introduce a notion of weak solutions for fully nonlinear elliptic PDEs known as the viscosity solution. Later, we will introduce another notion of weak solutions, known as Alexandrov solutions or generalized solutions, see Section~\ref{sec:alexandrov}. Other notions of weak solutions exist for such PDEs, for example Brenier solutions, see Villani~\cite{Villani1}.

\subsection{Fully Nonlinear Elliptic PDEs and Viscosity Solutions}\label{sec:viscosity}

Consider the function $F: \mathbb{R}^n \times \mathbb{R} \times \mathbb{R}^n \times S(n) \rightarrow \mathbb{R}$, where $S(n)$ denotes the set of $n \times n$ real symmetric matrices. We require that $F$ be elliptic, i.e. $F(x, p, r, X) \geq F(x, p, r, Y)$ for all $x \in \mathbb{R}^n$, $p \in \mathbb{R}$, $r \in \mathbb{R}^n$ and $X, Y \in S(n)$ such that $X \leq Y$ in the sense that $Y - X$ is a symmetric positive semi-definite matrix. We aim to define a weak solution of the PDE:
\begin{equation}\label{eq:elliptic}
F(x,u(x), Du(x), D^2u(x)) = 0,
\end{equation}
for $x$ in some open subset $O \subset \mathbb{R}^n$, possibly with boundary conditions on $\partial O$. A natural and fruitful notion of solutions for such PDE is furnished by the idea of viscosity solutions, introduced by various authors including Evans, Crandall, and Lions in the 1980's. The standard introduction to the subject is presented in Crandall, Ishii, and Lions~\cite{CIL}. First, we introduce the lower semi-continuous and upper semi-continuous envelopes of discontinuous functions.

\begin{definition}
Let $u: \overline{O} \rightarrow \mathbb{R}$. Then, the lower semicontinuous envelope of $u$ is defined as:
\begin{equation}
u_{*}(x) := \liminf_{y \rightarrow x, y \in \overline{O}} u(y).
\end{equation}
The upper semicontinuous envelope of $u$ is defined as:
\begin{equation}
u^{*}(x) := \limsup_{y \rightarrow x, y \in \overline{O}} u(y).
\end{equation}
\end{definition}
A similar notion can be defined for the function $F$. Now, we define viscosity solutions. It is important to restrict the class of test functions in the supersolution case to those on which the PDE is elliptic. Accordingly, we define $\mathcal{E}(F)$ as the space of $C^2(\overline{O})$ functions on which $F$ is elliptic. This prevents the definition of viscosity solution from failing in the supersolution case. We will define the notion of viscosity solutions on the closure of the set $O$. This allows for boundary conditions like Dirichlet or Neumann to be considered as part of the PDE and interpreted in the viscosity sense.
\begin{definition}\label{def:viscosity}
A function $u:\overline{O} \rightarrow \mathbb{R}$, is a viscosity subsolution of the second-order elliptic PDE~\eqref{eq:elliptic} if for every $x \in \overline{O}$ and every $\phi \in C^{2}(\overline{O})$ such that $u - \phi$ has a maximum at $x$, we have:
\begin{equation}
F_{*}(x, u^{*}(x), D\phi(x), D^2 \phi(x)) \leq 0.
\end{equation}
The function $u$ is a viscosity supersolution if for every $x \in \overline{O}$, and every $\phi \in C^{2}(\overline{O}) \cap \mathcal{E}(F)$ such that $u - \phi$ has a minimum at $x$, we have:
\begin{equation}
F^{*}(x, u_{*}(x), D\phi(x), D^2 \phi(x)) \geq 0.
\end{equation}
A function $u$ is a viscosity solution of the PDE~\eqref{eq:elliptic} if it is both a viscosity subsolution and a viscosity supersolution.
\end{definition}

\begin{remark}
Suppose that $u$ is continuous. Then, to test if $u$ is a sub-solution, it is sufficient to consider test functions $\phi \in C^{2}(\overline{O})$ such that for each point $x \in \overline{O}$ such that $u - \phi$ has a maximum we have $u(x) - \phi(x) = 0$. If $u$ is differentiable at $x$, then such test functions $\phi$ must satisfy $Du(x) = D\phi(x)$. Also, due to the local nature of this argument, it is sufficient to consider test functions $\phi$ such that beyond a certain fixed radius $r>0$, we have that $\phi(x)$ is larger than a certain designated bound, provided that $u - \phi$ still has a maximum at $x$. These simplifications allow for a more explicit construction of test functions, which will be useful to us later.
\end{remark}

\subsection{Optimal Transport}

The optimal transport problem introduces many of the useful concepts that are generalized in the prescribed Jacobian equation, so we provide a brief introduction here. First, we present the Monge formulation of the optimal transport problem, dating back to the eighteenth century, see Monge~\cite{monge}. This is in contrast to the Kantorovich formulation of optimal transport which will be introduced afterwards.

\subsubsection{Monge Problem of Optimal Transport}
Given probability measures $\mu$ and $\nu$ supported in $\mathbb{R}^n$, with supports in $\overline{\Omega}$ and $\overline{\Omega'}$, respectively. First, we ask whether or not it is possible to find a mapping that takes the mass of $\mu$ and redistributes it locally to becomes $\nu$. That is, we seek a mapping $T: \Omega \rightarrow \Omega '$ such that $\mu(A) = \nu(T^{-1}(A))$ for every Borel set $A \cap \Omega \subset \mathbb{R}^n$. As noted in Section~\ref{sec:introduction}, this is known as a pushforward map and is denoted by $T_{\#} \mu = \nu$. Defining a cost function $c:\mathbb{R}^n \times \mathbb{R}^n \rightarrow \mathbb{R}$, we aim to find the pushforward map $T$ that has the least overall ``total cost". That is, summing the unit cost function over the source measure, for each pushforward map $S$, we compute the value of the following functional:
\begin{equation}
C(S) = \int_{\Omega} c(x,T(x)) d\mu(x),
\end{equation}
and the goal is to find the pushforward map $T$ that minimizes the functional $C(S)$:
\begin{equation}
C(\mu, \nu) := \int_{\Omega} c(x,T(x)) d\mu(x) = \inf_{S_{\#}\mu = \nu} \int_{\Omega} c(x,S(x)) d\mu(x).
\end{equation}
Given $\mu$ and $\nu$, the set of pushforward maps may be empty. It is also possible that the infimum does not exist. However, if $\mu$ is absolutely continuous with respect to the Lebesgue measure, then for many cost functions such a minimizing map does exist and in most cases that are relevant for applications the minimizing map can be directly related to the gradient of a semi-concave function. More precise detail is given in Sections~\ref{sec:MA1} and~\ref{sec:OTGen1}.

\subsubsection{Kantorovich Problem of Optimal Transport}
The optimal transport problem presented above, usually known as the Monge problem of optimal transport, has a relaxation known as the Kantorovich problem, whose solution exists under very general circumstances, namely merely that the cost function is lower-semicontinuous, see Villani~\cite{Villani1}, for example. Instead of seeking a deterministic pushforward mapping $T$ between measures, we relax the problem to seek a joint probability measure $\pi$ on $\mathbb{R}^n \times \mathbb{R}^n$ where $\pi(A \times B)$ gives how much mass is moving from a Borel set $A \subset \mathbb{R}^n$ to a target Borel set $B \subset \mathbb{R}^n$. Thus, this allows for ``mass" splitting where mass is modeled by probability measures. Thus, the joint probability measure must satisfy $\pi(A \times \mathbb{R}^n) = \mu(A)$ and $\pi(\mathbb{R}^n \times B) = \nu(B)$ for all Borel sets $A, B \subset \mathbb{R}^n$, which means that $\pi$ has marginals $\mu$ and $\nu$. This condition can be also written as $p_{\#}\pi = \mu$ and $q_{\#} \pi = \nu$, where $p,q$ are the orthogonal projection maps $p: \mathbb{R}^n \times \mathbb{R}^n \rightarrow \mathbb{R}^n$ and $q: \mathbb{R}^n \times \mathbb{R}^n \rightarrow \mathbb{R}^n$ defined by $p(x,y)=x$ and $q(x,y) = y$.

The total cost given a joint probability measure is thus:
\begin{equation}
K(\pi) := \int_{\mathbb{R}^n \times \mathbb{R}^n} c(x,y) d\pi(x,y),
\end{equation}
and the Kantorovich problem of optimal transport is to compute the minimal cost over joint probability measure $\pi$ with marginals $\mu$ and $\nu$:
\begin{equation}
K(\mu, \nu) := \inf_{\pi: p_{\#}\pi = \mu, q_{\#} \pi = \nu} \int_{\mathbb{R}^n \times \mathbb{R}^n} c(x,y) d\pi(x,y).
\end{equation}
This is an infinite-dimensional linear programming problem. Therefore, when the source and target measures are sums of Dirac probability measures, the problem reduces to a finite-dimensional linear programming problem. The Kantorovich problem really is a relaxation of the Monge problem. In the case where the Monge solution exists, it is ``equal" to the Kantorovich solution in the sense that $\pi = (\text{Id} \times T)_{\#} \mu$, that is the support of $\pi$ concentrates about the graph of the pushforward map $T$. In some cases one can construct a minimizing sequence of Monge maps yet prove that there does not exists a minimizing Monge map and in other cases there may not exist a minimizing sequence of Monge maps.

In cases where the Kantorovich problem has a solution, and for some other mild restrictions on the cost function such as continuity and integrability, the total cost of the Kantorovich problem is equal to the supremum of its dual problem:
\begin{align}\label{eq:kdual}
K(\mu, \nu) = \sup_{\substack{(\varphi, \psi) \in L^{1}(\mu) \times L^{1}(\nu), 
\\ \varphi(x) + \psi(y) \leq c(x,y) \ \forall (x,y) \in \mathbb{R}^n \times \mathbb{R}^n}} \int_{\mathbb{R}^n} \varphi d\mu + \int_{\mathbb{R}^n} \psi d \nu.
\end{align}
since the inequality in the constraints is true for all $(x,y) \in \mathbb{R}^n \times \mathbb{R}^n$, it suggests that optimal $\varphi$ and $\psi$ are such that:
\begin{align}
\varphi(x) &\leq \inf_{y \in \mathbb{R}^n} c(x,y) - \psi(y) \\
\psi(y) & \leq \inf_{x \in \mathbb{R}^n} c(x,y) - \varphi(x),
\end{align}
with equality on $(x,y) \in \text{supp}(\pi)$ for optimal $\pi$. Therefore, $\varphi$ and $\psi$ can be chosen such that they are $c$-concave duals of each other.

When the optimal transport problem has a Monge solution $T$, the optimal Lagrange multiplier $\varphi$ is often intimately related to it. This is detailed in Sections~\ref{sec:MA1} and~\ref{sec:OTGen1} and generalized in Section~\ref{sec:PJE1}. This Lagrange multiplier $\varphi$ has a special name in the optimal transport literature. It is referred to as the potential function.

\subsection{Optimal Transport with Quadratic Cost Function}\label{sec:MA1}

When the cost function is a quadratic function of the distance between points $x, y \in \mathbb{R}^n$, i.e. $c(x,y) = \vert x - y \vert^2$, then the optimality conditions are very elegant. The optimal pushforward map is equal to the gradient of a convex function almost everywhere. Moreover, this convex function is the Lagrange multiplier $\varphi$ of the dual formulation of the Kantorovich problem. The precise relation between the optimal map and the convex function is summarized in the Brenier-McCann Theorem~\cite{maggi}. The original statement of the Brenier theorem~\cite{brenier} required the source measure $\mu$ to be absolutely continuous with respect to the Lebesgue measure on $\mathbb{R}^n$, in light of the fact that convex functions are well-known to be differentiable almost everywhere on the interior of their effective domains on $\mathbb{R}^n$, due to the Rademacher theorem. However, a further refinement of this differentiability result is that subtracting out the set of differentiable points from the essential domain of a convex function leaves only a set which is at most countably $(n-1)$-rectifiable in $\mathbb{R}^n$, see Theorem 5.1 of Maggi~\cite{maggi}, for example. Armed with this additional result, McCann~\cite{mccanngradientmaps} proved the following generalization of the Brenier theorem:
\begin{theorem}[Brenier-McCann]\label{thm:BM}
If $\mu$ is such that $\mu(S) = 0$ for every countably $(n-1)$-rectifiable set $S$ in $\mathbb{R}^n$, then for every $\nu$ there exists a lower semicontinuous and convex function $\phi: \mathbb{R}^{n} \rightarrow \mathbb{R} \cup \{+ \infty \}$ with set of differentiability points $F$ such that $\Omega = \text{int}(\text{dom}(\phi)) \neq 0$, $\mu(\mathbb{R}^n \setminus F) = 0$, $(\nabla \phi)_{\#} \mu = \nu$, $\overline{\nabla \phi(F \cap \Omega)} = \Omega '$. Furthermore, such a convex function is unique up to an additive constant if $\Omega$ is connected.
\end{theorem}

Using these facts and the fact that the pushforward map satisfies the Jacobian equation, we have that such a convex potential function is formally a solution of the following Monge-Amp\`{e}re PDE with second boundary value condition:
\begin{align}
g(Du(x)) \det D^2 u(x)) &= f(x), \\
Du(\Omega) &= \Omega '.
\end{align}
This PDE is elliptic on the space of convex functions. There exist measures $\mu$ and $\nu$ such that $u$ is smooth, so in some cases the solution can be interpreted in the classical sense. In some cases various notions of weak solutions are equivalent, see the book by Gutierrez~\cite{gutierrez} for example.

Note that the condition $Du(\Omega) = \Omega '$ can be reinterpreted by introducing a Hamiltonian defining function $H: \mathbb{R}^n \rightarrow \mathbb{R}$, where $H(x)$ is strictly negative for $x \in \Omega '$, equal to zero for $x \in \partial \Omega '$, and strictly positive for $x \in \mathbb{R}^n \setminus \Omega '$. Thus, the second boundary condition can be reinterpreted as the solution of the PDE being simultaneously a subsolution of a particular Hamilton-Jacobi equation. Thus, it stands to reason that the viscosity solution of the Monge-Amp\`{e}re second boundary problem is the viscosity solution of the following PDE:
\begin{equation}
\max \{ -g(Du(x)) \det D^2 u(x)) + f(x), H(Du(x)) \} = 0.
\end{equation}
We will pursue this idea further in Section~\ref{sec:modified}.

\subsection{Optimal Transport with More General Cost Functions}\label{sec:OTGen1}

When the cost function $c$ satisfies some hypotheses and is sufficiently regular and the source and target measures $\mu$ and $\nu$ are also sufficiently regular the optimal pushforward map exists and is equal to the $c$-exponential map of a $c$-convex function. That is, the optimal map solves the following equation $\mu$-a.e.:
\begin{equation}\label{eq:cexp}
D u(x) = D_{x} c(x,T(x)),
\end{equation}
for a $c$-convex function $u$, which is a Lagrange multiplier of the dual optimal transport problem. Assuming enough conditions on the cost function to invert the preceding equation for $T(x)$, then, $T(x) = \text{c-exp}_{x}(\nabla u(x))$, where the notation $\text{c-exp}_{x}$ denoted the $c$-exponential function at $x$ (which is precisely the inversion of Equation~\ref{eq:cexp} with respect to $T$). The function $u$ is $c$-convex, which means that there exists a function $v: \mathbb{R}^n \rightarrow \mathbb{R}$ such that $u(x) = \sup_{y \in \Omega '} \{-c(x,y) - v(y) \}$ for all $x \in \Omega$. The function $u$ then solves the following PDE:
\begin{align}\label{eq:OTPDE}
g(Du(x)) \det (D^2 u(x) + D^2_{xx} c(x,T(x))) &= \vert D^2_{xy} c(x,T(x)) \vert f(x), \\
T(\Omega) &= \Omega '.
\end{align}
%In great generality, $c$-convex function are semi-convex, which means that locally there exists a constant $C>0$ such that $u + C\vert \cdot \vert^2$ is convex. Consequently, $u$ is locally Lipschitz on the relative interior of their essential domains, the definition of subdifferential still holds locally, and the vast majority of differentiability results for convex functions also apply to $c$-convex functions.

We will make the following fundamental assumptions on $c$ for the rest of the paper from Ma, Trudinger and Wang~\cite{MTW}, which are the fundamental assumptions that make the above statements about the existence and characterization of an optimal mapping $T$ true: 

\begin{hypothesis}\label{hyp:c}
We make the following hypotheses on the cost function $c: \mathbb{R}^n \times \mathbb{R}^n \rightarrow \mathbb{R}$ for the remainder of the manuscript, unless otherwise noted:
\begin{enumerate}
\item The cost function $c$ belongs to $C^4(\bar{\Omega} \times \bar{\Omega} ')$ and $\Vert c \Vert_{C^4(\Omega \times \Omega ')} < \infty$.
\item For all $x \in \bar{\Omega}$, the mapping $y \mapsto - \nabla_{x} c(x,y)$ is injective on $\bar{\Omega} '$.
\item The cost function $c$ satisfies $\det D^2_{xy} c(x,y) \neq 0$ for all $(x, y) \in \bar{\Omega} \times \bar{\Omega} '$.
\item The cost-sectional curvature is non-negative. See Ma, Trudinger, and Wang~\cite{MTW} for a detailed overview of this condition and Loeper~\cite{LoeperReg} for geometric interpretations of this condition.
\end{enumerate}
\end{hypothesis}

In this manuscript, we will often claim that our potential functions are semi-convex. These are functions whose second derivatives are bounded from below locally.
\begin{definition}
A function $f: \mathbb{R}^n \rightarrow [-\infty, \infty]$ is semi-convex if, there exists a constant $C>0$ such that $f(x) + C \vert x \vert^2$ is convex locally.
\end{definition}
The utility of this claim is that semi-convex functions behave like convex in a local sense.
\begin{definition}
For a function $f: \mathbb{R}^n \rightarrow [-\infty, \infty]$, we define the effective domain of $f$, denoted by $\text{dom}(f)$ via:
\begin{equation}
\text{dom}(f) := \{x \in \mathbb{R}^n : f(x) < \infty\}.
\end{equation}
\end{definition}

Semi-convex functions $f$ are continuous in $\text{ri}(\text{dom}(f))$, differentiable almost everywhere in $\text{int}(\text{dom}(f))$. Furthermore, $f$ is sub-differentialiable almost everywhere in $\text{ri}(\text{dom}(f))$.

\begin{definition}
Let $f: \mathbb{R}^n \rightarrow [-\infty, \infty]$ be a convex function. Then, a subdifferential of $f$ at $x \in \mathbb{R}^n$, denoted by $\partial f(x)$ is the set $\{ y \in \mathbb{R}^n : f(z) \geq f(x) + y \cdot (z - x) + o(\vert z - x \vert), \}$. We say $f$ is subdifferentiable at $x$ if and only if $\partial f(x) \neq \emptyset$. We say $f$ is superdifferentiable at $x$ if $-\partial f(x) = \partial (-f)(x) \neq \emptyset$.
\end{definition}

Thus, we will be able to borrow nice regularity properties of convex functions for use on semi-convex functions. We have the following simple condition guaranteeing that the potential functions are semi-convex.
\begin{proposition}\label{prop:semiconcave}
Let $c$ be to $C^2$ with respect to both arguments. Then, $(\varphi, \psi)$ solving:
\begin{align}
\varphi(x) &= \sup_{y \in \mathbb{R}^n} -c(x,y) - \psi(y) \\
\psi(y) &= \sup_{x \in \mathbb{R}^n} -c(x,y) - \varphi(x),
\end{align}
are semi-convex functions.
\end{proposition}
\begin{proof}
The proof follows from noting that any $C^2$ function is semi-convex. Therefore, $\varphi$ is the pointwise infimum of semi-convex functions. 
and a function which is the pointwise infimum of semi-convex functions is semi-convex. Let $\vert x \vert \leq R$ for some $R>0$. Then, we know that there exists a $C' \geq 0$ such that:
\begin{equation}
\varphi(x) + C' \vert x \vert^2 = \sup_{y \in \mathbb{R}^n} \{ -c(x,y) - C' \vert x \vert^2 - \psi(y) \},
\end{equation}
i.e. $\varphi(x) + C' \vert x \vert^2$ is a pointwise infimum of convex functions for $\vert x \vert \leq R$. A pointwise infimum of convex functions is convex.
\end{proof}
For the remainder of the manuscript, we will assume that our $c$-convex potentials are semi-convex.

A fundamental result connecting the optimal Kantorovich plan with the potential function is the following:
\begin{proposition}[Kantorovich Optimality Theorem]\label{prop:connection}
Let $\pi$ be an optimal joint probability measure for the optimal transport problem with cost function $c$. Then, there exists an upper semi-continuous $c$-convex function $u: \mathbb{R}^n \rightarrow [-\infty, \infty)$ such that
\begin{equation}\label{eq:containment}
\text{supp}(\pi) \subset \partial_{c} u,
\end{equation}
where $\partial_{c} u$ is the $c$-subdifferential of $u$, defined by $\partial_{c} u(x) = \{ y \in \mathbb{R}^n: u(z) \geq u(x) - c(x,y) + c(z,y), \ \forall z \in \mathbb{R}^n \}$ and $\partial_{c} u := \cup_{x \in \mathbb{R}^n} \{x \} \times \partial_{c} u(x)$. Moreover, when Hypotheses~\ref{hyp:c} hold and $\mu$ does not give mass to countably $(n-1)$-rectifiable subsets of $\mathbb{R}^n$, then the $c$-concave function satisfying Equation~\eqref{eq:containment} coincides with the potential function. Such a potential function is unique up to additive constants. Furthermore, we have $u(x) + v(y) \leq -c(x,y)$ for all $x, y$ where $u$ and $v$ are the optimizers of the Kantorovich dual problem~\eqref{eq:kdual} with $u(x) + v(y) = -c(x,y)$ for $(x,y) \in \text{supp}(\pi)$.
\end{proposition}

Most of the Brenier-McCann theorem extends naturally to the case for more general cost functions. However, there are some additional assumptions that must be made. We adapt the result to the Euclidean case and under the Hypotheses~\ref{hyp:c}. For a very precise statement, we refer to Theorems 10.26 and 10.28 in Villani~\cite{villani2}, which is a distillation of the results from various sources, including, for example McCann and Gangbo~\cite{geometryOT}.
\begin{theorem}[Generalized Brenier-McCann Theorem]\label{thm:bmv}
Let $c$ satisfy the first two hypotheses of Hypotheses~\ref{hyp:c}. Let $\mu$ and $\nu$ have density functions $f$ and $g$ on $\mathbb{R}^n$. Then, there exists a $c$-convex function $u: \Omega \rightarrow \mathbb{R}$ such that $T$ satisfying $\nabla u(x) = \nabla_{x} c(x,T(x))$ is the unique (in law) optimal transport map sending $\mu$ to $\nu$. If, in addition, $\Omega$ is connected, then $u$ is unique up to additive constants.
%Let $\partial \Omega$ have dimension at most $n - 1$. Let $c$ satisfy Hypotheses~\ref{hyp:c} and $c$ is bounded below such that the optimal total cost of the Kantorovich problem $K(\mu, \nu) <\infty$. Let the cost function also satisfy some growth conditions ``at infinity", given by a technical condition in Villani called the $H\infty$ condition (see the discussion in Chapter 10 of Villani~\cite{villani2} regarding this condition). Let $\mu$ be such that if $S \subset \Omega$ is a set of dimension at most $n-1$, then $\mu(S) = 0$. Then, the equation $\nabla u(x) = -\nabla_{x} c(x,T(x))$ characterizes the unique transport map (unique in law) for a $c$-concave function $u$. If, in addition, $\Omega$ is connected, then $u$ is unique up to additive constants.
\end{theorem}

\subsection{Prescribed Jacobian Equations}\label{sec:PJE1}

The study of prescribed Jacobian equations was largely motivated by freeform optics problems and later in addition by economics applications, see Guillen~\cite{guillen}. On the analytical side, widespread attention was drawn to the study of such PDEs starting with the paper by Trudinger~\cite{Trudinger_GJE}. PJEs are a further generalization of generalized Monge-Amp\`{e}re equation, but lack a corresponding optimal transport formulation. Like the optimal transport problem, here we will have a pushforward map $T$ from a source measure $\mu$ to a target measure $\nu$ and an analogue of the joint probability measure $\pi$ and the potential function $u$ from the optimal transport problem. In the cases of interest for us, the pushforward mapping will depend on not only the gradient of a potential function, but also on the value of the potential function itself. Again, we emphasize that in the fullest generality it is not possible to formulate a variational problem in such general cases that are analogous to the optimal transport problem. In this section, we elect to present the main ideas, without having the reader get bogged down in the various structural assumptions that inevitably accompany discussions about prescribed Jacobian equations, see Guillen and Kitagawa~\cite{guillenkitagawa} and Trudinger~\cite{Trudinger_GJE} and~\cite{Trudinger_GJE2}, for the definitions of such conditions, which are generalizations of the MTW conditions~\ref{hyp:c}.

Consider the problem where we have a mapping $T: \Omega \times \mathbb{R} \times \mathbb{R}^n \rightarrow \Omega '$, but here we \textit{prescribe} the Jacobian of the map $T$ with a given function $\psi: \Omega \times \mathbb{R} \times \mathbb{R}^n \rightarrow \mathbb{R}$:
\begin{equation}\label{eq:generating}
\det DT(x, u(x), Du(x)) = \psi(x, u(x), Du(x)).
\end{equation}
We supplement this restriction on the Jacobian with the boundary condition $T(\cdot, u, Du)(\Omega) = \Omega '$. The choice of $\psi$ determines if it is measure preserving or not. Prescribed Jacobian equations in this kind of generality are not very well understood. For the sake of applications and in order to use existing analytical results, we reduce the scope of the problem in two key ways: i) we choose the map to be measure-preserving and ii) we impose that the mapping arises from a generating function. Thus these equations are also often referred to as generated Jacobian equations.

The measure-preserving case corresponds to the choice $\psi(x, z, p) = f(x)/g \circ T(x, z, p)$. In this case, we return to the familiar Jacobian equation~\eqref{eq:jacobian}, but with the pushforward map depending itself on a function $u$. We hope in many cases that $u$ can be solve in some sense the following PDE with second boundary condition:
\begin{align}\label{eq:PJEfirst}
\det DT(x, u, Du) &= f(x) / g(T(x, u, Du)), \ \ \ x \in \Omega \\
T(\cdot, u, Du)(\Omega) &= \Omega '.
\end{align}

%We assume that $T_{p}$ is invertible, in which case, we have:
%\begin{equation}
%\det(D^2 u - A(\cdot, u, Du)) = B(\cdot, u, Du),
%\end{equation}
%where $A = -Y_{p}^{-1}(Y_{x} + Y_{z} \otimes p)$, $B = (\det Y_{p})^{-1}\psi$.

Now, we fix a generating function $G: \mathbb{R}^n \times \mathbb{R}^n \times \mathbb{R} \rightarrow \mathbb{R}$. Suppose that given $u \in \mathbb{R}$ and $p \in \mathbb{R}^n$ the following system of equations can be solved uniquely for $Y \in \mathbb{R}^n$ and $Z \in \mathbb{R}$:
\begin{align}\label{eq:mappje}
G(x, Y, Z) &= u \\
G_{x}(x, Y, Z) &= p.
\end{align}
We now assume that $T$ satisfies the prescribed Jacobian equation ~\eqref{eq:jacobian} and that there exists a function $u$ such that $T$ can be expressed as a function of $u$ and $Du$ via the generating function, that is $T(x) = Y(x, u(x), Du(x))$, where $Y$ can be thus solved for in terms of $x$, $u$, and $Du$ Equation~\eqref{eq:generating}. Then, formally, the equation that $u$ solves is Equation~\eqref{eq:PJEfirst}. Expressed in terms of the generating function $G$, however, it is of the following form:
\begin{equation}\label{eq:PJE}
\det( D^2 u(x) - A(x, u(x), Du(x))) = B(x, u(x), Du(x)),
\end{equation}
where $A(x, u, p) = G_{xx}(x, Y, Z)$, $B(x, u, p) = \det E(x, Y, Z)\psi(x, u, p)$, where $E = [G_{xy} - (G_{z})^{-1} G_{xz} \otimes G_{y}]$ and $\psi$ is given, again, in the measure-preserving case by $\psi(x, z, p) = f(x)/g \circ T(x, z, p)$. This is, of course, supplemented with the second boundary condition $T(\Omega) = \Omega '$. The prescribed Jacobian equation is elliptic on the space of $G$-convex functions, that is functions $u$ such that $u(x) = \sup_{y} H(x, y, v(y))$ for some function $v: \mathbb{R}^n \rightarrow \mathbb{R}$ where $H$ is such that $G(x, y, H(x, y, u)) = u$ for every $x \in \Omega$, $y \in \Omega '$, also known as the dual of the generating function. Note that the quasi-linear case $G(x,y) = c(x,y) - z$ corresponds to the generalized Monge-Amp\`{e}re equation with cost function $c$.

We assume the conditions $A1$, $A2$, $A1^{*}$, $A3w$ from Trudinger~\cite{Trudinger_GJE2}, which are generalizations of Hypotheses~\ref{hyp:c} for the cost function. We then have the following result:
\begin{proposition}\label{prop:semic}
Let $H$ be $C^2$ with respect to its first argument and $G$ be $C^2$ with respect to its second argument, then $\varphi, \psi$ defined by:
\begin{align}
\varphi(x) &= \inf_{y \in \mathbb{R}^n} H(x, y, \psi(y)) \\
\psi(y) &= \inf_{x \in \mathbb{R}^n} G(x, y, \varphi(x)),
\end{align}
are both semi-concave functions.
\end{proposition}
for the remainder of the manuscript, we will assume that our $G$-convex functions are semi-convex.

\begin{remark}
For the Monge-Amp\`{e}re PDE in Section~\ref{sec:MA1} we have the special case $Y(x, y, z) = z$ and for the optimal transport PDE in Section~\ref{sec:OTGen1}, we have the special case where $Y$ is the $c$-exponential function $Y(x,y,z) = c-\text{exp}_{x}(z)$. For the more general prescribed Jacobian equation, the function $Y$ depends on all three of its arguments.
\end{remark}

Let us take a step backwards and examine an ``analogue" of this problem with the optimal transport problem, referring specifically to the last statement in Proposition~\ref{prop:connection}. Again, fix a generating function $G: \mathbb{R}^n \times \Omega \times \Omega ' \rightarrow \mathbb{R}$. With appropriate assumptions, see Trudinger~\cite{Trudinger_GJE}, we introduce a dual function $H: \Omega \times \Omega ' \rightarrow \mathbb{R}$ via $G(x, y, H(x, y, u)) = u$ for all $(x, y) \in \Omega \times \Omega '$ and $u \in \mathbb{R}$. Let $\varphi: \Omega \rightarrow \mathbb{R}$ and $\psi: \Omega ' \rightarrow \mathbb{R}$ be functions such that:
\begin{align}
\varphi(x) &\leq H(x, y, \psi(y)) \\
\psi(y) &\leq G(x, y, \varphi(x)),
\end{align}
for all $(x,y) \in \Omega \times \Omega '$. Let $\pi$ be a joint probability measure on $\Omega \times \Omega '$ with marginals $\mu$ and $\nu$, respectively,  and $\varphi$ and $\psi$ be such that:
\begin{align}
\varphi(x) &= H(x, y, \psi(y)) \\
\psi(y) &= G(x, y, \varphi(x)),
\end{align}
for all $(x,y) \in \text{supp}(\pi)$. Suppose that we have a deterministic matching, i.e. $\pi = (\text{Id} \times T)_{\#} \nu$ for some measurable mapping $T: \Omega \rightarrow \Omega '$. Then, $\varphi$ represents some kind of weak solution of the prescribed Jacobian equation, an observation that seems to have been made first in Guillen and Kitagawa~\cite{guillenkitagawa}.
%Via the generating function, we have that $A(x, u, p) = G_{xx}[x, Y(x, u, p), Z(x, u, p)]$ and $B(x, u, p) = \det E(x, Y, Z)\psi(x, u, p)$ where $E = [G_{xy} - (G_{z})^{-1} G_{xz} \otimes G_{y}]$. The important equations for determining $Y$ and $Z$ uniquely are:
%\begin{align}
%G_{x}(x, Y, Z) = Du \\
%G(x, Y, Z) = u.
%\end{align}
%In the case that $\psi$ is chosen for measure preservation and the target set is bounded, we have that $Y$ is bounded in $x$.

\subsection{Weak Interpretation of the Second Boundary Value Condition}\label{sec:2ndbvc}

The three types of PDEs considered above all contain the condition $T(\Omega) = \Omega '$, which we do not have a weak interpretation for yet, since this condition is applied globally and involves, in general, a set-valued function. In all the cases considered in this manuscript, the potential functions $u$ will be differentiable almost everywhere. Therefore, in the cases treated in this manuscript, we will be able to define the pushforward map from $\mu$ to $\nu$ almost everywhere via $T(x) := F(x, u(x), Du(x))$, for some function $F$ depending on which problem above we are considering. Since $\mu$ is absolutely continuous with respect to the Lebesgue measure on $\mathbb{R}^n$, we have that $T_{\#}\mu = \nu$ is well-defined even if $T(x) = F(x, u(x), Du(x))$ is defined almost everywhere. However, the second boundary condition needs a weak interpretation for each case above even at the points of non-differentiability. This is because, if $u$ is not differentiable everywhere in $\Omega$, then we cannot claim that $T(\Omega) = \Omega '$, since there will be ``holes" in $T(\Omega)$.

We define the Fenchel-Legendre transform of a function $f: \mathbb{R}^n : [-\infty, \infty]$:
\begin{definition}
Let $f: \mathbb{R}^n \rightarrow [-\infty, \infty]$. Then the Fenchel-Legendre transform of $f$, denoted by $f^{*}$ is the function:
\begin{equation}
f^{*}(y) = \sup_{x \in \mathbb{R}^n} \{x \cdot y - f(x) \}.
\end{equation}
\end{definition}

We have the following result:
\begin{proposition}\label{prop:subgrad}
There is equality in the Fenchel-Legendre inequality, i.e. $u(x) + u^{*}(y) = x \cdot y$ if and only if $y \in \partial u(x)$.
\end{proposition}
We define the following definition of satisfying the second boundary condition for the Monge-Amp\`{e}re PDE:
\begin{definition}
We say that $u$ satisfies the second boundary condition for the Monge-Amp\`{e}re equation if $\partial u(\Omega) = \Omega '$.
\end{definition}
\begin{remark}
As remarked above, we have $\partial u(x) = \{y \in \mathbb{R}^n : u(x) + u^{*}(y) = x \cdot y \}$. This equivalence will be used to define the generalization of the second boundary condition below.
\end{remark}

We now extend the above definitions to the generalized Monge-Amp\`{e}re equation:
\begin{definition}
Let $c: \mathbb{R}^n \times \mathbb{R}^n \rightarrow \mathbb{R}$ be a given cost function and let $f: \mathbb{R}^n \rightarrow [-\infty, \infty]$. Then the $c$-transform $f$, denoted by $f^{c}$ is the function:
\begin{equation}
f^{c}(y) = \inf_{x \in \mathbb{R}^n} \{c(x,y) - f(x) \}.
\end{equation}
Let $G: \mathbb{R}^n \times \mathbb{R}^n \times \mathbb{R} \rightarrow \mathbb{R}$ be a given generating function. Then, the $G$-transform of $f$, denoted by $f^{G}$ is defined as:
\begin{equation}
f^{G}(y) = \inf_{x \in \mathbb{R}^n} \{H(x,y,f(x)) \}.
\end{equation}
\end{definition}

We have the following definition, following Loeper~\cite{LoeperReg}.
\begin{definition}
The contact set of a function $f$ with respect to a cost function $c$ is denoted by:
\begin{equation}
T_{f}(x) := \{ y \in \mathbb{R}^n : f(x) + f^{c}(y) = -c(x,y) \}.
\end{equation}
The contact set of a function $f$ with respect to a generating function $G$ is given by:
\begin{equation}
G_{f}(x) := \{ y \in \mathbb{R}^n : f^{G}(y) = H(x, y, f(x)) \}.
\end{equation}
\end{definition}

Note that the contact set is simply a generalization of the subgradient map inspired by the natural generalization of Proposition~\ref{prop:subgrad}. Since we anticipate $u$ to be semi-convex, and hence possesses a non-empty sub-differential for every $x \in \Omega$, we would like to assert that the contact set satisfies $T_{u} (x) = \{ F(x, z): z \in \partial u(x) \}$ , where $F$ is obtained by inverting the equation $p = D_{x} c(x,y)$ for $y$ and, even though this is abuse of notation, $\partial u$ denotes the superdiffferential of a the semi-concave function $u$ at $x \in \Omega$. This is indeed the case under assumptions on $\Omega '$ and provided that the cost function $c$ has non-negative cost-sectional curvature, see Loeper~\cite{LoeperReg}.

An analogous situation arises in the prescribed Jacobian case, where conditions on $\Omega '$ and and a non-negative cross-curvature condition are sufficient to show that the contact set satisfies $G_{u}(x) = \{ F(x, u(x), z) : z \in \partial u(x) \}$, where $F$ is obtained by inverting the equation $p = D_{x} G(x,y,u(x))$ for $y$ and, again, $\partial u$ denotes the superdiffferential of a the semi-concave function $u$ at $x \in \Omega$, see Trudinger~\cite{Trudinger_GJE} for more details.

\begin{remark}
Note that these definitions are different than with some authors where they define the $c$-subdifferential to what we have defined as the contact set.
\end{remark}

For the generalized Monge-Amp\`{e}re equation and prescribed Jacobian equations, we have the following weak interpretation of satisfying the second boundary condition:
\begin{definition}
We say that $u$ satisfies the second boundary condition for the generalized Monge-Amp\`{e}re equation if $T_{u}(\Omega) = \Omega '$. Likewise, for the prescribed Jacobian equation this condition is $G_{u} (\Omega) = \Omega '$.
\end{definition}

Summarizing all this discussion, we have that under appropriate assumptions on $\Omega '$ and the cost function $c$ or the generating function $G$:

%\begin{proposition}
%Let $Y: \mathbb{R}^n \times \mathbb{R} \times \mathbb{R}^n \rightarrow \mathbb{R}$ be a map. We say that a semi-concave function $u$ satisfies the second boundary value condition if, defining the set-valued map $T(x):= Y(x, u(x), \partial u(x))$, we have $T(\Omega) = \Omega '$, where $\partial u$ denotes the super-differential of $u$, which is non-empty for all $x \in \Omega$.
%\end{proposition}

\subsection{Other Notions of Weak Solutions of PJEs}

In this manuscript, we introduce three notions of weak solutions of our PDEs of concern: viscosity solutions (already introduced in Section~\ref{sec:viscosity}), Brenier solutions, and Alexandrov or generalized solutions.

\subsubsection{Brenier Solutions}\label{sec:brenier}

From the optimal transport point-of-view, the most natural notion of weak solutions is that of the Brenier solution, since this is exactly the potential function we get from the Brenier-McCann theorem or the generalized Brenier-McCann theorem and it comes directly from the definition of the pushforward map $T$. Thus, we define:
\begin{definition}
For the Monge-Amp\`{e}re equation with second boundary condition, a convex function $u$ is a Brenier solution iff $\nabla u _{\#}\mu = \nu$.
\end{definition}
\begin{definition}
For the generalized Monge-Amp\`{e}re equation with second boundary condition, a $c$-concave function $u$ is a Brenier solution iff $T_{\#}\mu = \nu$ for $T$ satisfying $\nabla u(x) = -\nabla_{x} c(x, T(x))$ for $\mu$-almost every $x \in \Omega$.
\end{definition}
\begin{definition}
For the prescribed Jacobian equation with second boundary condition, a $G$-convex function $u$ is a Brenier solution iff $T_{\#}\mu = \nu$ for $T$ satisfying Equation~\eqref{eq:mappje} where $u = u(x)$ and $p = \nabla u(x)$ for $\mu$-almost every $x \in \Omega$.
\end{definition}
\begin{remark}
Note that many authors write the definition of Brenier solutions in terms of how the maps act on Borel sets. For example, for a Brenier solution, this would be that $\mu(\nabla u^{-1}(B)) = \int_{\nabla u^{-1}(B)} f(x)dx = \int_{B} g(y)dy = \nu(B)$, for any Borel set $B \subset \mathbb{R}^n$, where $\nabla u^{-1}(B) := \{ y \in \mathbb{R}^n : \nabla u(y) \in B \}$.
\end{remark}

\subsubsection{Alexandrov Solutions}\label{sec:alexandrov}

Another very natural notion of weak solutions is the Alexandrov (or generalized) solution. Although this is a stronger notion of solution than Brenier solution, it is more ``natural" from the point of view of PDEs. We motivate it here.

\begin{definition}
A convex function $u: \mathbb{R}^n \rightarrow [-\infty, \infty]$ is an Alexandrov solution of the Monge-Amp\`{e}re equation if for every Borel set $B \subset \Omega$, we have:
\begin{equation}
\int_{E} f(x) dx = \int_{\partial u(E)}g(y)dy.
\end{equation}
\end{definition}
This is not exactly equivalent to the condition $\partial u_{\#} \mu = \nu$, but rather $\mu = \partial u^{\#} \nu$, that is $\partial u$ is a pullback map from $\nu$ to $\mu$. These two conditions yield the same result under the well-known conditions that the target set $\Omega'$ is convex, due to Caffarelli~\cite{caffreg}, which was instrumental in connecting the optimal transport literature and the classical regularity theory of Monge-Amp\`{e}re equations, going back to seminal results by Alexandrov~\cite{alexandrov}, Bakelman~\cite{bakelman2}, Pogorelov~\cite{pogorelov}, Cheng-Yau~\cite{chengyau} among others:
\begin{theorem}[Caffarelli]\label{thm:alexandrov}
If $f$ and $g$ are both bounded away from $0$ and $\infty$ and both $\Omega$ and $\Omega '$ are convex and bounded, then Brenier solutions and Alexandrov solutions for the Monge-Amp\`{e}re equation coincide.
\end{theorem}
The result by Caffarelli was extended in Remark 7 by Cordero-Erausquin and Figalli~\cite{cef} to the case where $\Omega$ and $\Omega'$ can be unbounded:
\begin{theorem}
Assume that $\partial \Omega$ is a measure zero set and that $\Omega '$ is convex. Let $f, 1/f, g, 1/g$ be $L^{\infty}_{\text{loc}}$ functions. Then, the Brenier solution is an Alexandrov solution.
\end{theorem}

We also have the following definition of the Alexandrov solution for the generalized Monge-Amp\`{e}re and prescribed Jacobian equations:
\begin{definition}
Let $u: \mathbb{R}^n \rightarrow [-\infty, \infty]$ be a semi-concave function. Then $u$ is an Alexandrov solution of the generalized Monge-Amp\`{e}re equation if and only if, for every Borel set $E \subset \Omega$, we have
\begin{equation}
\int_{E} f(x)dx = \int_{T_{u}(E)} g(y)dy.
\end{equation}
The function $u$ is an Alexandrov solution of the prescribed Jacobian equation if and only if, for every Borel set $E \subset \Omega$, we have
\begin{equation}
\int_{E} f(x)dx = \int_{G_{u}(E)} g(y)dy.
\end{equation}
\end{definition}
The full result showing when Brenier solutions are Alexandrov solutions for both unbounded source and target domains to the best of the author's knowledge has not been written down, but the following extension to the general case was done by Jiang~\cite{jiang} (which, recall, includes the generalized Monge-Amp\`{e}re equation as a subcase):
\begin{theorem}
Assume that $\Omega$ is bounded and conditions $A1$, $A1^{*}$, $A2$, $A3w$ and $A4w$ are satisfied as defined in Jiang~\cite{jiang} and $f$ and $g$ are bounded away from zero. Then, an Alexandrov solution of the PJE is a Brenier solution. If $\Omega '$ satisfies a further geometric condition (it is a $G^{*}$ convex set), see the theorem statement in Theorem 1.1 of Jiang~\cite{jiang}, then a Brenier solution is also an Alexandrov solution.
\end{theorem}
\begin{remark}
This result does not require the target set $\Omega '$ to be bounded.
\end{remark}

Given additional assumptions on the source and target densities (they must be lower semi-continuous and upper-semicontinuous, respectively), we have the following connection between Alexandrov and viscosity solutions.
\begin{proposition}
Let $f$ be lower semi-continuous and $g$ be upper semi-continuous. For the Monge-Amp\`{e}re equation, Alexandrov solutions are viscosity solutions in open subsets of $\Omega$.
\end{proposition}
\begin{proof}
As noted in Hamfeldt~\cite{HamfeldtBVP2}, this follows from a simple adaptation to the proof given Proposition 1.3.4 in Guti\'{e}rrez~\cite{gutierrez}. Namely, in our case $f$ is lower-semicontinuous and $g$ is upper-semicontinuous.
\end{proof}
We can adapt this proof to the generalized Monge-Amp\`{e}re or prescribed Jacobian cases, with the same lower and upper semi-continuity assumptions on $f$ and $g$, respectively, as follows:
\begin{proposition}\label{prop:alexPJE}
Let $c(x,y) = h( \vert x - y \vert)$, where $h'$ is strictly increasing and $c$ satisfies Hypotheses~\ref{hyp:c}. Then, Alexandrov solutions are viscosity solutions in open subsets of $\Omega$ for the generalized Monge-Amp\`{e}re equation. For the prescribed Jacobian case, we assume the hypotheses of Lemma 4.4 in Trudinger~\cite{Trudinger_GJE}, then Alexandrov solutions are viscosity solutions in open subsets of $\Omega$ for the prescribed Jacobian equation case.
\end{proposition}
\begin{proof}
Again, we adapt the proof in Guti\'{e}rrez~\cite{gutierrez}. We highlight the relevant changes here. For the supersolution case, the choice of test function should be $c$-convex (or $G$-convex). Since both $u$ and $\phi$ are semi-convex and we are only concerned in a small neighborhood (see the proof for details), we can modify them to be convex functions by adding $C \vert x \vert^2$ for some $C>0$. We then apply the result that if $\phi_{1} \leq \phi_{2}$ for convex functions $\phi_{1}$ and $\phi_{2}$ in a compact set with non-empty interior $B \subset \mathbb{R}^n$ and $\phi_{1} = \phi_{2}$ on $\partial B$, we have $\partial \phi_{2}(B) \subset \partial \phi_{1} (B)$. Applying this, we get the result immediately for the $c$-convex case with the standard assumptions on the cost function, see Hypothesis (which results in the magnitude of the mapping $T_{u}$ monotonically increasing as a function of the magnitude of the subgradient of $u$). The same result for the $G$-convex case is proved in Lemma 4.4 of Trudinger~\cite{Trudinger_GJE} where we again get that if $\phi_{1} \leq \phi_{2}$ for $G$-convex functions $\phi_{1}$ and $\phi_{2}$ in a compact set with non-empty interior $B \subset \mathbb{R}^n$ and $\phi_{1} = \phi_{2}$ on $\partial B$, we have $\partial \phi_{2}(B) \subset \partial \phi_{1} (B)$. Using these tools and slightly modifying the proof of Theorem 1.3.4 in Gutierrez~\cite{gutierrez}, we get the final result.
\end{proof}

\begin{remark}
It should also be noted that with appropriate assumptions, see Caffarelli~\cite{caffreg}, Ma, Trudinger, and Wang~\cite{MTW}, or Trudinger~\cite{Trudinger_GJE}, we have $C^2$ interior regularity and hence the three notions of solutions coincide.
\end{remark}

We note that unlike for the Monge-Amp\`{e}re equation or the generalized Monge-Amp\`{e}re equation (results stated in the Brenier-McCann theorem~\ref{thm:BM} and the generalized Brenier-McCann theorem~\ref{thm:bmv}), solutions of prescribed Jacobian equations are not unique up to additive constants. The picture may be more complicated, but solutions are ``foliated" in a similar sense, which follows from a result from Rankin~\cite{rankin}:
\begin{theorem}\label{thm:foliations}
Let the generating function $G$ satisfy conditions $A1$, $A1^{*}$ and $A2$ from Trudinger~\cite{Trudinger_GJE}. Let the density functions $f$ and $g$ be $C^{1}$. Let $u, v \in C^{1,1}(\Omega)$ be $G$-convex Alexandrov solutions of the prescribed Jacobian equation with second boundary condition in Equation~\eqref{eq:PJEfirst}. If there is $x_0 \in \Omega$ such that $u(x_0) = v(x_0)$, then $u \equiv v$ in $\Omega$.
\end{theorem}
\begin{remark}
Therefore, if we know, for a point $x_0 \in \Omega$, the value of a solution of such a PJE, then this uniquely identifies the solution. Note, the same result is true in the case where the PJE reduces to the generalized Monge-Amp\`{e}re equation with second boundary condition. This ``foliating" property of solutions of such PDEs will be used in designing numerical discretization in Section~\ref{sec:discretization}.
\end{remark}
In some cases, it can be explicitly showed that for any $x_0 \in \Omega$, and $u_0 \in \mathbb{R}$, there exists an Alexandrov solution $u$ satisfying $u(x_0) = u_0$. Theorem 3.5 of the thesis of Rankin~\cite{rankinthesis} shows this for some additional hypotheses on $G$ and for bounded source domains.

The definition of Alexandrov and viscosity solutions in $\Omega$ also apply even if the boundary conditions are, say, Dirichlet boundary conditions, though the issue of existence of Alexandrov solutions in this case is a bit more delicate. However, for the Monge-Amp\`{e}re and generalized Monge-Amp\`{e}re cases we have existence results for continuous Dirichlet data, see Theorem 12.1 in Bakelman~\cite{bakelman} and Theorem 6.12 in Gutierrez and Nguyen~\cite{gutierreznguyen}, respectively. We will need results concerning Alexandrov solutions for the Dirichlet problem in Section~\ref{sec:modified}. Specifically, we will use the result for the Monge-Amp\`{e}re equation with Dirichlet data in Proposition~\ref{prop:snd}, for the generalized Monge-Amp\`{e}re equation with Dirichlet data in Proposition~\ref{prop:genMAcase}, and we will have to assume the existence of an Alexandrov solution satisfying continuous Dirichlet data for the prescribed Jacobian equation in Proposition~\ref{prop:PJEcase}.

\section{Applications}\label{sec:applications}
Here, we outline various applications of solving prescribed Jacobian equations. As indicated in Section~\ref{sec:PDEs}, many applications will arise from the plethora of applications of optimal transport. However, as the framework for prescribed Jacobian equations extends beyond the case of optimal transport, we will set aside some space for introducing applications specifically requiring the full generality of prescribed Jacobian equations in Sections~\ref{sec:p2nf} and~\ref{sec:stablematching}.

There are an overwhelming number applications of optimal transport and its extensions, outlined in Section~\ref{sec:OTapplications}. Many applications arise from either computing the total cost $K(\mu, \nu)$, the optimal pushforward mapping $T$, the optimal Kantorovich plan $\pi$, and/or the potential function $(u, v)$. Here, we focus on applications which require the computation of potential functions and/or pushforward mappings. We detail many applications of optimal transport and then follow this exposition with a more detailed introduction of two applications which specifically require the full generality of the prescribed Jacobian equation: certain problems arising in freeform optics and stable matching of agents in economics.

\subsection{Applications of Optimal Transport}\label{sec:OTapplications}

The applications of optimal transport and its generalizations are myriad, since, for example, i) the Kantorovich distance can be used to define a distance between probability measures known as the Wasserstein distance (a.k.a. Earth-mover's distance) serving as an often preferable alternative to the Kullback-Liebler divergence often used in statistics to compare distributions, ii) one can define a ``fluid mechanics" continuous version of optimal transport can be defined known as the Benamou-Brenier formulation, which involves minimizing an energy functional subject to a continuity equation, whose natural generalizations have been used to define unbalanced optimal transport and many other extensions, iii) one can define a Riemannian metric on the geodesically complete Wasserstein probability space of $2$-integrable probability measures and consequently define interpolation between probability measures as geodesics between measures, which are precisely the paths of measures in the Benamou-Brenier formulation, iv) the optimal transport problem can be ``regularized" by various terms, the most famous being an entropy term, which has allowed, for example, for the fast computation of the resulting approximate optimal transport problem and has connected this entropy-regularized problem with the Shr\"{o}dinger bridge problem, v) the Riemannian metric in Wasserstein space has allowed for the definition of a Wasserstein gradient, which has been used to derive the PDEs governing weak gradient flows of various physically relevant energy functionals, vi) one can look for joint probability measures having $m$-marginal distributions and minimize an overall cost, a problem known as the Wasserstein barycenter problem which finds the ``center of mass" distribution of $m$ distributions and vii) one can define optimal transport between different metric measure spaces, known as Gromov-Wasserstein, which has found many recent applications in machine learning.

An interesting application which we highlight here that requires the computation of a pushforward map is in sampling in Bayesian inference problems. All solutions of the PDEs in Section~\ref{sec:PDEs} can be used to construct a pushforward map from the source measure $\mu$ to the target measure $\nu$, provided that such a pushforward map exists. In particular, in the case of the Monge-Amp\`{e}re equation appearing in Section~\ref{sec:MA1}, the pushforward map $T(x) = \nabla u(x)$ is unique in law. In the case where the cost function from optimal transport is more general in Section~\ref{sec:OTGen1}, the mapping is the form $T(x) = F(x, \nabla u(x))$, where $F$ is the $c$-exponential map from $\mathbb{R}^n$ to $\mathbb{R}^n$ and is, again, unique in law. In the most general case treated in this manuscript, the case of PJEs, outlined in Section~\ref{sec:PJE1}, the pushforward map can be written as $T(x) = F(x, u(x), \nabla u(x))$, where $F$ is known as the $G$-exponential map, but we lose uniqueness in law. By the definition of the pushforward map, if we have a random variable $X \sim \mu$, then $T(X) \sim \nu$. Thus, once a pushforward map is computed from a distribution $\mu$ that is relatively simple to sample from, function evaluations (and interpolation) can be used to sample from a desired target distribution $\nu$. This provides an alternative to Markov chain Monte Carlo (MCMC) techniques, see Moselhy and Marzouk~\cite{bayesian} for an overview of the possible drawbacks of MCMC.

\subsection{Freeform Optics}\label{sec:freeformoptics}

In many freeform optics problems, we use perfect reflectors and/or refracting lenses made form homogeneous material to reshape a source light intensity pattern to a desired target light intensity pattern. In the geometric optics regime, light is reflected via Snell's law and refracted via the law of refraction. Since the ambient material and lens material are assumed to be homogeneous, light travels in straight lines until it encounters a reflector surface or the boundary of a lens refractor.

Here we highlight two cases, i) where a freeform optics problem can be related to an optimal transport problem in Euclidean space with a cost function that arises from the physical constraints of the problem and the laws of reflection for geometric optics and ii) where a freeform optics problem does not have an optimal transport formulation, but can be formulated using a PJE with second boundary condition.

\subsubsection{Optimal Transport Application: Parallel to Parallel Reflector}\label{sec:p2p}

Suppose we have two parallel planes (affine sets) $P_1$ and $P_2$ in $\mathbb{R}^3$, whose orthogonal distance is $L>0$ and sets $X \subset \mathbb{R}^2$ and $Y \subset \mathbb{R}^2$. Without loss of generality, by applying an affine transformation, we consider the case where $P_1 := \{x \in \mathbb{R}^3 : x_3 = 0 \}$ and $P_2 := \{ x \in \mathbb{R}^3 : x_3 = L \}$. We are given a source light intensity function $f: X \rightarrow \mathbb{R}$, where and a target light intensity pattern $g: Y \rightarrow \mathbb{R}$, where $f(x) > 0$ and $g(x) > 0$ and $f,g$ are integrable functions on $X$ and $Y$, respectively. We define the shapes of two reflectors via the functions $u_1 : X \rightarrow \mathbb{R}$ and $u_2: Y \rightarrow \mathbb{R}$, where $u_i(x) \geq 0$ for all $x \in \mathbb{R}^2$ and $i = 1, 2$.

The physical problem is as follows. Suppose we have parallel light that originates in $P_1$ and travels in the positive $x_3$-direction. The light reflects off the first reflector $R_1 := \{ x \in \mathbb{R}^3: (x_1, x_2, u_1(x_1, x_2)) \}$ according to Snell's law. We suppose that we can position a second reflector with shape $R_2 := \{ x \in \mathbb{R}^3 : (x_1, x_2, L - u_2(x_1, x_2)) \}$ upon which the light hits, is reformed via Snell's law into parallel light, and impinges on $P_2$.

Mathematically, we model source light as emitting from points $x \in \mathbb{R}^2$. To each point is associated a vector $\hat{T}(x) \in \mathbb{R}^3$, which encodes where the light would travel after reflecting off $R_1$. Based on the physical location of $R_2$ and its shape, the light hits $R_2$ at a point whose $(x_1,x_2)$-coordinate given by $T(x) \in \mathbb{R}^2$. Thus, $T: \mathbb{R}^2 \rightarrow \mathbb{R}^2$ represents the $(x_1,x_2)$-coordinate transformation of the source to the target.

When we say we desire to transform our source light intensity pattern $f$ to our target intensity pattern $g$, we mean that we hope that $T$ is a pushforward map from the probability measure $\mu$ to the measure $\nu$ with density functions $f$ and $g$, respectively.

The total optical length of light from a point on $P_1$ to $P_2$, reflecting off $R_1$ and $R_2$ is a constant, which we call $V$. We define $\beta := V - L$. The mapping $T$ can be solved for in terms of $u_1$ and $x$ alone (since the second reflector merely reshapes the light back to being parallel) and it is given by $T(x) = x + \beta \nabla u_1(x)$. Using this relation between $T$ and $u_1$, we can solve for $u_1$ by formally considering it as a solution of an optimal transport PDE~\eqref{eq:OTPDE} with cost function $c(x,y) = - \frac{\beta^2 + 2 \beta L - \Vert x - y \Vert^2}{2\beta}$, see more details about this problem and related problems in the thesis of Yadav~\cite{YadavThesis}.

The fact that the potential function for the optimal transport problem is unique up to an additive constant has an immediate physical interpretation in terms of geometric optics. In this parallel-to-parallel system, the shape of $R_1$ is the same regardless of if $R_1$ is positioned farther from $P_1$.

\subsubsection{PJE Application: Parallel to Near-Field}\label{sec:p2nf}

The setup of the parallel to near-field problem mirrors closely the setup of the parallel to parallel problem in Section~\ref{sec:p2p}. Suppose we have an affine set $P$ in $\mathbb{R}^3$ and sets $X \subset \mathbb{R}^2$ and $Y \subset \mathbb{R}^2$. Without loss of generality, by applying an affine transformation, we consider the case where $P := \{x \in \mathbb{R}^3 : x_3 = 0 \}$. We are given a source light intensity function $f: X \rightarrow \mathbb{R}$, where and a target light intensity pattern $g: Y \rightarrow \mathbb{R}$, where $f(x) > 0$ and $g(x) > 0$ and $f,g$ are integrable functions on $X$ and $Y$, respectively. We define the shape of a single reflector via the function $u : X \rightarrow \mathbb{R}$, where $u(x) \geq 0$ for all $x \in \mathbb{R}^2$.

The physical problem is as follows. Suppose we have parallel light that originates in $P$ and travels in the positive $x_3$-direction. The light reflects off the reflector $R := \{ x \in \mathbb{R}^3: (x_1, x_2, u(x_1, x_2)) \}$ according to Snell's law and impinges back on $P$.

Mathematically, we model source light as emitting from points $x \in \mathbb{R}^2$. To each point is associated a vector $T(x) \in \mathbb{R}^2$, which denotes the coordinates on $P$ of where light returns to $P$. Thus, $T: \mathbb{R}^2 \rightarrow \mathbb{R}^2$ represents the $(x_1,x_2)$-coordinate transformation of the source to the target.

Again, when we say we desire to transform our source light intensity pattern $f$ to our target intensity pattern $g$, we mean that we hope that $T$ is a pushforward map from the probability measure $\mu$ to the measure $\nu$ with density functions $f$ and $g$, respectively.

The mapping $T$ can be solved for in terms of $u$ and $x$ alone and is given by $T(x) = x +2u \nabla u / (1 - \Vert \nabla u \Vert^2)$. Using this relation between $T$ and $u$, we can solve for $u$ by formally considering it as a solution of a PJE~\eqref{eq:OTPDE} with generating function $G(x,y, z) := \frac{1}{2z} - \frac{z}{2} \Vert x - y \Vert^2$. For more detail, see the thesis of Romijn~\cite{romijnthesis}.

Recall that in the case that the PJE does not reduce to a generalized Monge-Amp\`{e}re equation, solutions are not unique up to an additive constant, but rather foliated in a more complicated way, see Theorem~\ref{thm:foliations}. This has an immediate physical interpretation in terms of geometric optics. In this parallel-to-near-field system, the distance the reflector is away from the plane $P$ determines the required shape. That is, if $R$ is moved farther away, it must have a different shape in order to achieve the desired irradiance.

\subsection{Stable Matching in Economics}\label{sec:stablematching}

The matching problem finds a wide variety of applications in economics. Matching problems that under some assumptions can be reduced to solving a generalized Monge-Amp\`{e}re equation are known as matching problems with transferable utility. These problems will, in some cases, have a direct interpretation in terms of optimal transport. Such applications arise in matching problems for marriage markets, labor markets, and housing markets. Matching problems that under some further assumptions can be reduced to solving a prescribed Jacobian equation are known as matching problems with non-transferable utility. They arise in problems such as matching students to schools, organ exchange markets, and centralized job assignment, see Section 3 of Galichon, Kominers, and Weber~\cite{galichon} for more detail. Problems with non-transferable utility do not have an optimal transport interpretation.

Let $\Omega, \Omega '$ be two sets, for example in $\mathbb{R}^n$, which describe agents. We label $\Omega$ as the set of buyers and $\Omega '$ as the set of sellers, respectively. We also define a generating function $G: \Omega \times \Omega ' \times \mathbb{R} \rightarrow \mathbb{R}$, where $G(x, y, v)$ describes the maximal utility a buyer of type $x \in \Omega$ can get from a seller of type $y \in \Omega '$ while providing a utility $v$ to the seller. In the case where $G(x,y,v) = c(x,y) - v$, this is known as transferable utility, that is there is a cost of matching a buyer $x$ and seller $y$, and the maximal utility of this transaction conferred onto the buyer is the cost of matching $x$ with $y$ minus exactly the utility (of the monetary transaction) that the buyer gives the seller, which is known as transferable utility, or perfect transferable utility. In the fullest generality, $G(x,y,z)$ will be, of course, strictly decreasing as a function of its large argument, but the maximal utility is not exactly the cost of the monetary transaction from $x$ to $y$, but rather takes into account income effects or taxation, hence this case is known as non-transferable utility or imperfect transferable utility. We impose the following fundamental hypotheses on $G$:
\begin{hypothesis}\label{hyp:econ}
The generating function $G$ is continuous, strictly decreasing in its third argument, and satisfies the condition $G(x, y, \cdot)$ is surjective onto $\mathbb{R}$ for all $x, y \in \Omega \times \Omega '$.
\end{hypothesis}

The generating function and Hypothesis~\ref{hyp:econ} allows for defining a dual generating function $H: \Omega ' \times \Omega \times \mathbb{R} \rightarrow \mathbb{R}$ as the solution to $u = G(x, y, H(y, x, u))$ for each $x \in \Omega$, $y \in \Omega '$ and $u \in \mathbb{R}$ that also satisfies the corresponding inverse relationship $v = H(y, x, G(x, y, v))$. The economic interpretation of the dual generating function and the utility function $u$ are identical.

On each set $\Omega$ and $\Omega '$, we define measures $\mu$ and $\nu$ denoting distributions of buyer and seller types. The most general model also introduces reservation utility profiles $\underline{u} : \Omega \rightarrow \mathbb{R}$ and $\underline{v} : \Omega \rightarrow \mathbb{R}$ which describe the utilities agents receive when remaining unmatched.

Matching between agents will be modeled via a joint probability distribution $\lambda$ on $\Omega \times \Omega '$, where, since some buyers and sellers may remain unmatched, have to satisfy the constraints:
\begin{align}\label{eq:matching}
\lambda(\Omega, B) &\leq \nu(B) \\
\lambda(A, \Omega ') &\leq \mu(A),
\end{align}
for measurable sets $A, B$. The measures $\mu$ and $\nu$ here are not normalized to be probability measures. Therefore, there may be ``more" buyers than sellers, or vice versa.

\begin{definition}
A balanced model is one such that $\mu(\Omega) = \nu(\Omega ')$.
\end{definition}
\begin{definition}
A full match is one where there is equality in the constraints~\eqref{eq:matching}, that is all agents are matched and none are unmatched.
\end{definition}
%\begin{remark}
%In this case, a match satisfies the relations~\eqref{eq:matching}, but with equality.
%\end{remark}

\begin{definition}
An outcome is a triple $(\lambda, u, v)$, a matching, which is a joint probability measure on $\Omega \times \Omega '$, and two utility functions $u: \Omega \rightarrow \mathbb{R}$ and $v: \Omega ' \rightarrow \mathbb{R}$ that satisfy:
\begin{align}
u(x) &= G(x, y, v(y)) \\
v(x) &= H(y, x,u(x)),
\end{align}
for all $(x,y) \in \text{supp}(\lambda)$. Also, $u(x) \geq \underline{u}(x)$ and $v(y) \geq \underline{v}(y)$ for all $x \in \text{supp}(\mu - p_{\#}\lambda)$ and $y \in \text{supp}(\nu - q_{\#}\lambda)$, where $p: \Omega \times \Omega ' \rightarrow \Omega$ and $q: \Omega \times \Omega ' \rightarrow \Omega '$ are defined by $p(x,y) = x$ and $q(x,y) = y$.
\end{definition}

\begin{definition}
A full outcome is one where all agents are matched.
\end{definition}
\begin{remark}
Note that a full matching for a balanced model satisfies the same constraints on joint probability measures from optimal transport, provided that the underlying space in which the sets $\Omega$ and $\Omega '$ lie are Polish spaces, which is usually the most general setting for the fundamental theory of optimal transport, see Villani~\cite{Villani1}.
\end{remark}

We now define a stable outcome for utility profiles $u$ and $v$:
\begin{definition}
An outcome is stable if $u$ and $v$ satisfy:
\begin{align}
u(x) \geq \underline{u}(x), &\ \forall x \in \text{supp}(\mu) \\
v(y) \geq \underline{v}(y), &\ \forall y \in \text{supp}(\nu),
\end{align}
and
\begin{align}
u(x) \geq G(x, y, v(y)) \\
v(y) \geq H(y, x, u(x)),
\end{align}
for all $(x,y) \in \text{supp}(\mu) \times \text{supp}(\nu)$.
\end{definition}
\begin{remark}
Note that in the definition of an outcome and stable outcome, the difference lies in the domain on which the inequalities or equalities are expected to hold. Note that $\text{supp}(\lambda) \subset \text{supp}(\mu) \times \text{supp}(\nu)$. In fact, this can be strict containment, for example, when there is a deterministic matching between buyers and sellers, where $\lambda = (\text{Id} \times T)_{\#}\mu$ for some measurable function $T: \Omega \rightarrow \Omega '$.
\end{remark}

In the case that $G(x,y,z) = c(x,y) - z$ (known as the quasilinear or transferable utility case), then a result in the continuum case proved by Gretsky et al.~\cite{gretsky} showed that the total surplus, defined by the functional:
\begin{equation}
\lambda[c] := \int_{X \times Y} c(x,y) d \lambda(x,y)
\end{equation}
is minimized among stable matches. This clearly connects the stable matched outcomes for balanced models with the Kantorovich problem of optimal transport. 
Thus, for such problems, the search for an outcome $(\lambda, u, v)$ is equivalent to finding the Kantorovich plan $\lambda$ minimizing the total surplus and the $c$-convex dual functions $(u,v)$ which are maximizers of the Kantorovich dual problem of optimal transport.

Thus, results from optimal transport can be applied directly in proving that for balanced models, full stable outcomes exist for certain quasilinear generating functions (linear with respect to the third argument), i.e. $G(x,y,z) = c(x,y) - z$, where $c$ satisfies the usual requirements for optimal transport problems. Additionally, in this case the stable matching problem is ``equivalent" to the problem of hedonic pricing with quasi-linear preferences, in the sense that a stable outcome of the matching problem $(\lambda, u, v)$ can be used to construct a hedonic equilibrium, and likewise a hedonic equilibrium can be used to construct a stable matching. That is, they are equivalent in the sense that neither problem is more general than the othersee Chiappori, McCann, and Nesheim~\cite{hedonic}. In the case where the buyer distribution has a density function, there exists a deterministic matching between buyers and sellers, which is constructed from solving for the pushforward map $T$ via the optimal transport PDE~\eqref{eq:OTPDE}. Then, the deterministic matching is given by $\lambda = (\text{Id} \times T)_{\#} \mu$.

In the case that the generating function is not quasilinear the optimality conditions for stable outcomes forces the utility functions $u$ and $v$ to be $G$- and $H$-conjugates of each other. Defining the set:
\begin{equation}
\Gamma_{u, v} := \{ (x,y) \in X \times Y : u(x) = G(x, y, v(y)), v(y) = G(y, x, u(x))\},
\end{equation}
N\"{o}ldeke and Samuelson ~\cite{stablematching} showed in Proposition 5 that for balanced models, if $\lambda$ is a full match, then $(\lambda, u, v)$ is a full outcome if and only if $\text{supp}(\lambda) \subset \Gamma_{u, v}$. This then provides the connection with the prescribed Jacobian equation. The connection drawn between these two seemingly disparate problems was first noted in Guillen and Kitagawa~\cite{guillenkitagawa}, although whether or not the regularity hypotheses defined therein are appropriate for such economics problems has yet to be completely elucidated. The connections between the two problems was further emphasized in the review article of Guillen~\cite{guillen}.

Assuming conditions on $\mu$ and $G$, the set $\Gamma_{u, v} \subset (\text{Id} \times T)_{\#} \mu = \nu$ for some pushforward map $T: X \rightarrow Y$ such that $T_{\#} \mu = \nu$. Thus, we have that $\lambda = (\text{id} \times T)_{\#} \mu = \nu$ and $T$ can be solved for by solving Equation~\eqref{eq:mappje} for $Y$. Thus, assuming sufficient regularity, we again have that $T(x) = F(x, u(x), Du(x))$, where $u$ solves the prescribed Jacobian equation with second boundary condition. Regularity is assured under various technical requirements, see Trudinger~\cite{Trudinger_GJE, Trudinger_GJE2} and Guillen and Kitagawa~\cite{guillenkitagawa}.

\section{Modified PDEs}\label{sec:modified}
Modifying elliptic PDEs by incorporating nonlocal constraints via a maximum operator has been fruitful in constructing convergence proofs for the solution of certain monotone finite difference schemes, see, for example. Hamfeldt~\cite{HamfeldtBVP2, hamfeldt2}, Hamfeldt and Lesniewski~\cite{HL_LagrangianGraphs}, and Hamfeldt and Turnquist~\cite{HT_OTonSphere}. Here we propose a similar approach. In our case, we have three nonlocal constraints:
\begin{itemize}
\item A convexity constraint, that is for the Monge-Amp\`{e}re equation solutions solutions are \textit{a priori} convex, for the generalized Monge-Amp\`{e}re equation they are $c$-convex, and for PJEs they are $G$-convex,
\item The second boundary condition $T(\Omega) = \Omega'$, see Section~\ref{sec:2ndbvc},
\item \textit{A priori} local Lipschitz bounds, See Appendix~\ref{app:lipschitz} for explicit estimates.
\end{itemize}

\subsection{Convexity Constraint}\label{sec:convexity}

The PJEs proposed in this manuscript are elliptic provided that, formally, $D^2 u(x) - A(x, u(x), Du(x)) \geq 0$. Since $A$ is a symmetric matrix and $A(x, u, p) = G_{xx}(x, Y,Z)$, then this corresponds to all second directional derivatives of $u(x) + G(x, T(x), Z(x))$ being non-negative. That is,
\begin{equation}
\lambda_{1}(D^2 u(x) + A(x, u(x), Du(x))) = \min_{\vert \hat{n} \vert = 1}\frac{\partial}{\partial \hat{n}(x)} (u(x) + G(x, T(x), Z(x))) \geq 0.
\end{equation}
In the case of optimal transport with the quadratic cost function, this simply reduces to requiring that, formally, $\lambda_{1}(D^2 u(x)) = \min_{\vert \hat{n} \vert = 1}\frac{\partial}{\partial \hat{n}(x)} u(x) \geq 0$ and in the case with more general cost functions the condition becomes $\lambda_{1}(D^2 u(x) - c_{xx}(x, T(x))) = \min_{\vert \hat{n} \vert = 1}\frac{\partial}{\partial \hat{n}(x)} (u(x) - c(x,T(x))) \geq 0$.

\subsection{Hamiltonian Defining Function}\label{sec:hamilton}

In the case where the $\partial \Omega' \neq \emptyset$, we use a usual continuous Hamiltonian defining function $\hat{H}: \mathbb{R}^n \rightarrow \mathbb{R}$, which is an idea that has been noted in Urbas~\cite{Urbas}, used for monotone schemes in Froese~\cite{FroeseTransport}, and in Hamfeldt~\cite{HamfeldtBVP2}, where:
\begin{align}
\begin{cases}
\hat{H}(y)<0, & \text{for} \ y \in \Omega ', \\
\hat{H}(y) = 0 & \text{for} \ y \in \partial \Omega ', \\
\hat{H}(y)>0 & \text{for} \ y \in \mathbb{R}^n \setminus \Omega '.
\end{cases}
\end{align}

We also aim to impose a Lipschitz constraint using a local Lipschitz function, $\hat{L}: \Omega \rightarrow \mathbb{R}$, which encodes the explicit local Lipschitz constraints from Appendix~\ref{app:lipschitz}. We use this to define the Lipschitz function $L: \Omega \times \mathbb{R}^n \rightarrow \mathbb{R}$ defined by:
\begin{equation}
L(x, p) := \vert p \vert - \hat{L}(x).
\end{equation}
Let $T(x) = Y(x, u(x), Du(x))$. Then, we define the modified Hamiltonian defining function $H : \Omega \times \mathbb{R} \times \mathbb{R}^n \rightarrow \mathbb{R}$ via:
\begin{equation}
H(x, s, p) := \max \{ \hat{H}(Y(x, s, p)), L(x, p) \}.
\end{equation}

In various cases, this simplifies:
\begin{itemize}
\item If $\Omega = \mathbb{R}^n$, we choose $H = L$.
\item If $\Omega$ and $\Omega$ are both bounded, then $H = \hat{H}$, a l\`{a} Hamfeldt~\cite{HamfeldtBVP2} for the Monge-Amp\`{e}re case.
\end{itemize}

\subsection{Modified PDE}
Our goal is to find a $G$-convex $u$ solving the prescribed Jacobian equation in the viscosity sense for $x \in \Omega$:
\begin{multline}\label{eq:original}
F(x, u(x), Du(x), D^2u(x))) := \\
-g(T(x))\det(D^2u(x) - A(x, u(x), Du(x))) + B(x, u(x), Du(x)) = 0,
\end{multline}
with specific choices of functions $A$ and $B$ from Sections~\ref{sec:MA1},~\ref{sec:OTGen1}, and ~\ref{sec:PJE1}.
with $T(\Omega) = \Omega '$ interpreted in the weak sense, see Section~\ref{sec:2ndbvc}. With the end goal of solving this problem numerically, instead, we propose solving the following modified PDE:
\begin{multline}\label{eq:modified}
\max \{-g(T(x))\det(D^2u(x) - A(x, u(x), Du(x))) + B(x, u(x), Du(x)), \\
-\lambda_{1}(D^2 u(x) - A(x, u(x), Du(x))), H(x, u(x), Du(x)) \} = 0, x \in \overline{\Omega}.
\end{multline}
Thus, we must establish equivalence between solutions of the original PDE with its constraints and those of the modified version.

\subsection{Equivalence of Solutions}

In this section, we assume that potential functions are viscosity solutions of $F(x, u(x), Du(x), D^2 u(x)) = 0$ for $x \in \Omega$ satisfying the second boundary condition in the weak sense of Section~\ref{sec:2ndbvc}, and are convex, $c$-convex, or $G$-convex depending on whether they are solutions of the Monge-Amp`{e}re, generalized Monge-Amp\`{e}re, or prescribe Jacobian equations. %Unless otherwise stated, we also assume that the source and target densities $f, g$ are continuous and bounded away from zero. These are not necessary conditions.

%In some parts in this section, we will require an approximation of the problem, where the solution is known to be smooth. Here we describe this approximation.

%\begin{proposition}\label{prop:convergencesmooth}
%Let $\mu$ have compact support on a convex set and have smooth density $f>0$, $\nu$ has finite $p$th moment and support on a convex set, where $p \geq 4$ and $p > n$ and has smooth density function $g>0$. Then, defining $\nu_{\epsilon}$ to be the probability measure with density $g_{\epsilon}$ satisfying $g_{\epsilon}(x) = g(x)/\nu(B_{1/\epsilon}(0))$ if $x \in B_{1/\epsilon}(0)$ and $g_{\epsilon} = 0$ otherwise. Then, letting $u_{\epsilon}$ denote the potential function from $\mu$ to $\nu_{\epsilon}$, we have that $u_{\epsilon}$ is smooth and $u_{\epsilon} \rightarrow u$ pointwise in $\Omega$. In fact, explicit rates of convergence can be obtained. This then implies that $Du_{\epsilon} \rightarrow Du$ almost everywhere, in fact $Du_{\epsilon}(x) \rightarrow Du(x)$ for points of differentiability of $u$.
%\end{proposition}
%\begin{proof}
%Smoothness is due to the standard regularity results of Caffarelli~\cite{caffreg}. The convergence of $u_{\epsilon}$ to $u$ is due to results from Delalande and M\'{e}rigot~\cite{merigot1} and Turnquist~\cite{pointwise}. The last statement follows from Theorem 24.5 of Rockafellar~\cite{rockafellar}.
%\end{proof}

\subsubsection{Convex Viscosity Solutions of Original PDE Satisfying Second Boundary Condition are Viscosity Solutions of Modified PDE}

First, we demonstrate that a convex viscosity solution of the Monge-Amp\`{e}re equation satisfying the second boundary condition and appropriate local Lipschitz estimate is a viscosity solution of the modified PDE:
\begin{proposition}\label{prop:mod1}
Convex viscosity solutions of the Monge-Amp\`{e}re PDE which satisfy $\partial (\Omega) = \Omega '$, $\vert \nabla u (x) \vert \leq \hat{L}(x)$ for each point of differentiability of $u$ in $\Omega$, where $\hat{L}$ is the local Lipschitz function defined in Section~\ref{sec:hamilton} are viscosity solutions of the modified PDE.
\end{proposition}
\begin{proof}
First note, that if $u$ is a viscosity supersolution of the original PDE, then, by the property of the maximum operator it is automatically a viscosity supersolution of the modified PDE~\eqref{eq:modified}. Therefore, we only need to prove the subsolution case.

At points of non-differentiability,  the super-differential of $u$ is the empty set, since $u$ is convex. Therefore, there does not exist a $\phi \in C^2(\overline{\Omega})$ such that $u - \phi$ has a local maximum at $x$. Therefore, we only need to check that $u$ satisfies the condition for being subsolution of the modified PDE at points of differentiability of $u$. At such points, the only test functions we may use are those such that $Du(x) = D\phi(x)$. Thus, $u$ is a viscosity solution of $H(x, u(x), Du(x))\leq 0$.

%Since $u$ is a convex viscosity solution satisfying $\vert \nabla u(x) \vert \leq \hat{L}(x)$ for points $x$ of differentiability of $u$.  Therefore, we see that $u$ is a viscosity subsolution of $\vert \nabla u(x) \vert - \hat{L}(x) = 0$. Since $\partial u(\Omega) \subset \Omega '$, we have that $Du(x) \in \Omega '$ and hence $u$ is a viscosity subsolution of $H(x, Du(x)) \leq 0$.

At a point of differentiability, w.l.o.g., we may choose $\phi$ such that $0 = u(x)-\phi(x) > u(y) - \phi(y)$ for $y$ in some neighborhood of $x$ and $D u(x) = D \phi(x)$. Suppose that $-\lambda_{1}(D^2 \phi(x)) > 0$. Then, this would imply that there exists a second directional derivative $\frac{\partial^{2}}{\partial \hat{n}(x)^{2}} \phi(x) <0$. However, $\phi(y) > u(y)$ for $y$ in a neighborhood around $x$. Since $u$ is convex, $\phi(y) > u(y) \geq u(x) + D u(x) \cdot (y - x) = \phi(x) + D \phi(x) \cdot (y - x)$. But, there exist points near $x$ such that $\phi(y) < \phi(x) + D \phi(x) \cdot (y - x)$ by second-order Taylor expansion near $x$ in the direction where the second directional derivative is negative. This is a contradiction, and hence $u$ is a viscosity subsolution of $-\lambda_{1}(D^2u(x)) \leq 0$. Therefore, $u$ is a viscosity subsolution of the modified PDE~\eqref{eq:modified}, and therefore, we have that $u$ is a viscosity solution of the modified PDE.
\end{proof}

We now extend the above result to the case of generalized Monge-Amp\`{e}re equation and PJE.

\begin{proposition}\label{prop:mod2}
$c$-convex viscosity solutions of the PJE which satisfy the local Lipschitz constraint and the second boundary condition in a weak sense are viscosity solutions of the modified PDE.
\end{proposition}
\begin{proof}
As in Proposition~\ref{prop:mod1}, we only need to prove the subsolution case. To show that $u$ is a viscosity subsolution of $H(x, u(x), Du(x))\geq 0$ is the same as in Proposition~\ref{prop:mod1}.

The proof for $u$ being a viscosity subsolution of the convexity constraint is done in Lemma 5 of Hamfeldt and Turnquist~\cite{HT_OTonSphere} for the generalized Monge-Amp\`{e}re case. The PJE case can be obtained via a generalization of this argument. Let $u - \phi$ have a local maximum at $x_0$, where $\phi \in C^2(\overline{\Omega})$. Then, w.l.o.g. let $0 = u(x_0) - \phi(x_0) \geq u(x) - \phi(x)$ for $x$ near enough to $x_0$. 

In Trudinger~\cite{Trudinger_GJE}, it is noted that a $G$-convex function $u$ can be written as $u(x_0) \geq G(x_0, y, v(y))$ for $v:\Omega' \rightarrow \mathbb{R}$, and $y \in \Omega '$ and equality is attained when $y^{*} = T_u(x_0)$, that is $y^{*}$ is the $G$-exponential map of $u$ at $x_0$. Thus,
\begin{equation}
0 = u(x_0) - \phi(x_0) \geq u(x) - \phi(x) \geq G(x,y^{*},v(y^{*})) - \phi(x),
\end{equation}
and the maximum of the smooth function $w(x):= G(x,y^{*},v(y^{*})) - \phi(x)$ occurs at $x_0$, since $w(x_0) = 0$. The second-order optimality condition for this is thus $D^2 \phi(x_0) - G_{xx}(x_0, y^{*}, v(y^{*})) = D^2 \phi(x_0) - A(x_0, u(x_0), Du(x_0)) \geq 0$ and hence $u$ is a viscosity subsolution of $-\lambda_{1}(D^2 u(x) - A(x, u(x), Du(x))) \leq 0$.
\end{proof}

\subsubsection{Classical Solutions are Equivalent up to Uniqueness}

Now, we begin to show the other direction of implication. We start by simply showing that classical solutions of the modified PDE satisfy the second boundary condition. The fact that smooth solutions are $G$-convex and satisfy the \textit{a priori} local Lipschitz bounds should be clear.

\begin{proposition}\label{prop:smoothbvp2}
Classical solutions of the modified PDE~\eqref{eq:modified} satisfy the second boundary constraint and the prescribed Jacobian equation.
\end{proposition}
\begin{proof}
By the definition of $f$ and $g$, we have $\int_{\Omega} f(x)dx = \int_{\Omega '} g(y)dy$. Let $u$ be a classical solution of the modified PDE. Then, the corresponding pushforward map $T(x) = F(x, u(x), Du(x))$ is smooth and is a classical subsolution of the Jacobian equation $-g(T(x)) \det(DT(x)) +f(x) \leq 0$.

By the fact that $H(x, u(x), D u(x)) \leq 0$ (in fact $H(x, u(x), D u(x)) < 0$ for $x \in \Omega$ by choosing the local Lipschitz bounds accordingly), we have $T(\Omega) \subset \Omega '$, by the definition of the Hamiltonian defining function. Furthermore, integrating the Jacobian equation over $\Omega$, we get:
\begin{align}\label{eq:integrals}
\int_{\Omega '} g(y)dy &= \int_{\Omega} f(x)dx \\
&\leq \int_{\Omega} g(T(x)) \det(DT(x)) dx \\
&=\int_{T(\Omega)} g(y) dy \\
&\leq \int_{\Omega '} g(y) dy < \infty.
\end{align}
Hence, we conclude that $T(\Omega) = \Omega '$ and the second boundary constraint is satisfied. Suppose that $F(x,u(x), Du(x), D^2u(x))<0$ for some $x \in |\Omega$. By continuity, this is true for an open neighborhood $X$ around $x$. Thus, using this fact and repeating the computation in Equation~\eqref{eq:integrals} leads to the contradiction $\int_{\Omega '} g(y)dy < \int_{\Omega '}g(y)dy$.
\end{proof}

Hence, by Propositions~\ref{prop:mod1}~\ref{prop:mod2} and~\ref{prop:smoothbvp2}, we conclude:
\begin{theorem}
A $G$-convex $C^2(\Omega)$ function $u$ is a solution of the PJE satisfying the second boundary condition if and only if it is a classical solution of the modified PDE.
\end{theorem}

\subsubsection{Continuous Viscosity Solutions of Modified PDE}

Now, we examine the non-smooth case, but we assume that we have continuous viscosity solutions. This continuity assumption is satisfied by the limit of discrete solutions in Section~\ref{sec:convergence}.

It is not \textit{a priori} clear that solutions of the modified PDE are unique up to an additive constant and coincide with solutions of our original PDE with convexity constraint and satisfy the second boundary condition. However, in certain situations we can rigorously show this. First, we have the result that continuous viscosity solutions of the modified PDE for the Monge-Amp\'{e}re equation are convex. This is a result from Theorem 1.1 in Oberman~\cite{ObermanConvEnv}:
\begin{proposition}\label{prop:convex}
A continuous viscosity solution $u: \Omega \rightarrow \mathbb{R}$ of the modified PDE for the Monge-Amp\`{e}re equation is convex in $\Omega$.
\end{proposition}
%\begin{proof}
%At this point, 
%By Theorem 1.1 in Oberman~\cite{ObermanConvEnv}, we have that $u^{*}$ is a convex function. Suppose that $u_{*} \neq u^{*}$ for some $x_{0}$ in $\Omega$. By the continuity of $u^{*}$ in $\Omega$, we have then that there exists a $x_0 \in \Omega$ such that $u_{*}(x_0) < u^{*}(x_0)$. Let $\phi \in C^2(\Omega)$ be such that $u - \phi$ has a local minimum at $x_0$. There exists such a $\phi$, since $u_{*}(x_0) < u^{*}(x_0)$. Furthermore, we may choose $\phi$ such that $\phi(x_0) = u_{*}(x_0)$. We may also take $\det D^2 \phi(x_0)$ and $\vert D\phi(x_0) \vert$ to be as large as we want, since $u_{*}(x_0) < u^{*}(x_0)$. Hence, we have that, for such a choice of $\phi$, $G^{*}(x_0, u(x_0), D\phi(x_0), D^2 \phi(x_0)) = \max \{ F^{*}(x_0, u(x_0), D\phi(x_0), D^2 \phi(x_0)), H(x_0, u(x_0), D\phi(x_0)), -\lambda(D^2 \phi(x_0)) \} < 0$, in contradiction to the assumption that $u_{*}$ is a viscosity supersolution. Hence, we must have $u^{*}(x_0) = u_{*}(x_0)$ for every $x_0 \in \Omega$ and hence $u = u_{*} = u^{*}$ is convex in $\Omega$.
%\end{proof}

By adapting the same argument using the local semi-convexity property of $c$-convex and $G$-convex solutions, we obtain:
\begin{proposition}\label{prop:Gconvex}
A continuous viscosity solution $u: \Omega \rightarrow \mathbb{R}$ of the modified PDE for the generalized Monge-Amp\`{e}re equation is $c$-convex in $\Omega$. A continuous viscosity solution $u: \Omega \rightarrow \mathbb{R}$ of the modified PDE for the prescribed Jacobian equation is $G$-convex in $\Omega$.
\end{proposition}

We can readily prove for all three equations that the contact set of a viscosity solution of the modified PDE maps to a subset of $\Omega'$.
\begin{proposition}\label{prop:subsolutionMA}
Let $u$ be a viscosity solution of the modified PDE for the Monge-Amp\`{e}re equation. Then $\partial u(\Omega) \subset \Omega '$.
\end{proposition}
\begin{proof}
Since $u$ is convex, by Proposition~\ref{prop:convex}, we have that $u$ has a non-empty subdifferential for all $x \in \Omega$ and $u$ is differentiable almost everywhere on $\Omega$. Let $x_0$ be a point of differentiability of $u$. Since $u$ is a viscosity solution, we have $H(x_0, Du(x_0)) \leq 0$. Since every extreme point in the subdifferential of $u$ at $x \in \Omega$ is the limit of sequences $\{ \nabla u(x_k) \}$ for some $x_k \rightarrow x$ (see, for example Theorem 25.6 in Rockafellar~\cite{rockafellar}, we have that every $y \in \partial u(x)$ satisfies $H(x, y) \leq 0$. Hence, we have $\partial u(\Omega) \subset \Omega '$.
\end{proof}

We can extend this result to the general case:
\begin{proposition}\label{prop:subsolution}
Let $u$ be a viscosity solution of the modified PDE for the generalized Monge-Amp\`{e}re or the prescribed Jacobian equation. Then the contact set maps the source domain $\Omega$ to a subset of the target domain $\Omega '$.
\end{proposition}
\begin{proof}
Since in both cases, $u$ is semi-convex, we treat them both here. Since $u$ is semi-convex, it has a non-empty subdifferential at every point $x \in \Omega$ and is differentiable almost everywhere in $\Omega$. Recall that any semi-convex function can be locally turned into a convex function locally by adding a term of the type $C\vert x \vert^2$ for an appropriate constant $C>0$.

At points of differentiability, we have $H(x, u(x), Du(x)) \leq 0$. At points of non-differentiability, the sub-differential is such that extreme points of the super-differential are limits of nearby gradients, again by Theorem 25.6 in Rockafellar~\cite{rockafellar}. Since $\partial (u + C \vert \cdot \vert^2) = \partial u(x) + \{ 2Cx \}$, we have that bounds for the subgradients of of the local convexified version of $u$ at $x$ translate back to bounds on the subgradients of $u$ at $x$. Thus, for any vector $y \in \partial u(x)$ we have $H(x, u(x), y) \leq 0$. Thus, we have that the contact set maps the source domain to subsets of the target domain.
\end{proof}

Showing that for viscosity solutions of the modified PDE the image of the contact set over the source domain is equal to the target domain is a little more challenging. For the case of the Monge-Amp\`{e}re PDE, we may utilize Lemma 2.6 of Hamfeldt~\cite{HamfeldtBVP2}.
\begin{proposition}\label{prop:snd}
Let $u$ be a viscosity solution of the modified PDE for the Monge-Amp\`{e}re PDE where $\Omega$ and $\Omega '$ are both convex and $\Omega '$ is bounded. Then, $u$ satisfies the second boundary value condition in the sense that $\partial u (\Omega) = \Omega '$.
\end{proposition}
\begin{proof}
Directly using Lemma 16 in Hamfeldt~\cite{HamfeldtBVP2}, we get:
\begin{equation}
\int_{\partial u(E)} g(y)dy \geq \int_{E} f(x)dx,
\end{equation}
for strictly convex sets $E \subset \Omega$. Since we have that $u$ is a viscosity subsolution of $H(x, Du(x))$, we have that $\partial u(E) \subset \Omega '$. First, we assume $\Omega$ is bounded.

Fix a point $x_1 \in \Omega$. Let $r_1>0$ be the largest radius such that that $B_{r_{1}}(x_1) \subset \Omega$. Define $\Omega_{1} := \Omega \setminus B_{r_{1}}(x_1)$. Then, $\Omega_1$ is either empty or has non-empty interior. Then, $| \Omega_{1} | = | \Omega | - | B_{r_{1}}(x_1) |$. Continuing in this way, we see by the property of the Lebesgue measure and since $\Omega_{k}$ is open for any $k \geq 1$, we have that we can form a disjoint union $A$ of open Euclidean balls such that $A \subset \Omega$ and for any $\epsilon>0$ we have $| \Omega | \leq | A | + \epsilon$. Using this, the fact that $f$ and $g$ are integrable, and the fact that $|\partial u(A_1) \cap \partial u(A_2) | = 0$ for $A_1$ and $A_2$ disjoint, see Lemma 1.1.12 of Gutierrez~\cite{gutierrez}, we see that for any $\epsilon>0$ we can find such a set $A$ such that:
\begin{align}
\int_{\Omega '} g(y)dy - \epsilon &= \int_{\Omega}f(x)dx - \epsilon \\
&\leq \int_{A} f(x)dx \\
&\leq \int_{\partial u(A)} g(y)dy.
\end{align}
Taking $\epsilon \rightarrow 0$, we see that:
\begin{equation}
\int_{\Omega '}g(y)dy = \int_{\Omega} f(x)dx \leq \int_{\partial u(\Omega)} g(y)dy,
\end{equation}
and thus $\Omega ' \subset \partial u(\Omega)$. We extend this to unbounded $\Omega$ by taking a sequence of Euclidean balls $\{ B_{r_{k}}(x_0) \}_{k \geq 1}$, where $r_1>0$, $x_0 \in \Omega$ and $r_{k} \rightarrow \infty$ and $r_k$ strictly monotonically increase in $k$. Then, we examine $\Omega_{k} := \Omega \cap (B_{r_{k+1}}(x_0) \setminus B_{r_{k}}(x_0))$ and apply the result to each $\Omega_{k}$ successively. Employing Proposition~\ref{prop:subsolutionMA}, we get that $\partial u(\Omega) = \Omega '$.
\end{proof}
This result can be extended to the generalized Monge-Amp\`{e}re case, provided that we assume that the generalized Monge-Amp\`{e}re equation satisfies a comparison principle, a result that is currently lacking in the literature.
\begin{proposition}\label{prop:genMAcase}
Let $u$ be a viscosity solution of the modified PDE for the generalized Monge-Amp\`{e}re equation where $\Omega '$ is bounded and $c$-convex (see Loeper~\cite{LoeperReg}). Assume the hypotheses of Theorem 6.12 of Guti\'{e}rrez and Nguyen~\cite{gutierreznguyen}. Suppose that the generalized Monge-Amp\`{e}re equation on a $c$-convex set $\Omega$ satisfies a comparison principle, i.e. if $u$ is an upper semi-continuous subsolution and $v$ is a lower semi-continuous supersolution then $\sup_{y \in \Omega} (u - v)(y) = (u-v)(x)$ for some $x \in \partial \Omega$. Then, $u$ satisfies the second boundary value condition in the sense that $T_{u} (\Omega) = \Omega '$.
\end{proposition}
\begin{proof}
We adapt the proof given in Lemma 16 of Hamfeldt~\cite{HamfeldtBVP2} with the relevant changes. Let $u$ be a viscosity solution of the modified PDE for the generalized Monge-Amp\'{e}re equation.

First, we need to guarantee the existence of an Alexandrov solution of a generalized Monge-Amp\`{e}re equation with continuous Dirichlet data given by $u$ on the boundary of a strictly $c$-convex set $E$. This is furnished with the hypotheses from Theorem 6.12 of Guti\'{e}rrez and Nguyen~\cite{gutierreznguyen}. We thus construct an Alexandrov solution $v_{\epsilon}$ solving the generalized Monge-Amp\`{e}re equation on $E$ with Dirichlet boundary data equal to $u$.

Using the fact that Alexandrov solutions are viscosity solutions on $E$, see Proposition~\ref{prop:alexPJE} and then assuming the comparison principle holds for viscosity solutions on $E$, we utilize the argument in Proposition~\ref{prop:alexPJE} to conclude that $T_{v_{\epsilon}}(E) \subset T_{u}(E) \subset \overline{\Omega}$. The remainder of the argument is identical to that for Lemma 16 in Hamfeldt~\cite{HamfeldtBVP2}, except for that we use the contact set of $u$ and not the subdifferential map of $u$. We end up with the conclusion that for every strictly $c$-convex set $E \subset \Omega$, we have:
\begin{equation}
\int_{T_{u}(E)} g(y)dy \geq \int_{E} f(x)dx.
\end{equation}
To finish, we adapt the proof in Proposition~\ref{prop:snd}. We can approximate $\Omega$ with the disjoint union of open strictly $c$-convex sets. We also that with the standard assumptions on the cost function, the set $|T_{u}(A_1) \cap T_{u}(A_2) | = 0$. This follows immediately from a modification of the proof of Theorem 1.1.12 in Guti\'{e}rrez~\cite{gutierrez}, which follows simply from the fact that the contact set is a singleton almost everywhere in $\Omega$, since $u$ is differentiable almost everywhere. Thus, the only set on which $T_{u}(A_1)$ and $T_{u}(A_2)$ could have overlap is a set on which $u$ is non-differentiable, which is a measure zero set. Thus, we may conclude, as in Proposition~\ref{prop:snd} that:
\begin{equation}
\int_{\Omega '}g(y)dy = \int_{\Omega} f(x)dx \leq \int_{T_{u}(\Omega)} g(y)dy.
\end{equation}
Thus, we conclude $\Omega' \subset T_{u}(\Omega)$. Combining this with Proposition~\ref{prop:subsolution} we have the result that $T_{u}(\Omega) = \Omega '$.
\end{proof}

To extend the result to the case of PJEs, we need to assume the existence of an Alexandrov solution solving a Dirichlet problem with continuous boundary data and also a comparison principle. These results are, again, to best of the author's knowledge lacking in the literature. Thus, we have:
\begin{proposition}\label{prop:PJEcase}
Let $u$ be a viscosity solution of the modified PDE for the prescribed Jacobian equation where $\Omega '$ is bounded and $G$-convex, see Trudinger~\cite{Trudinger_GJE}. Suppose that the prescribed Jacobian equation on a $G$-convex set $\Omega$ satisfies a comparison principle, i.e. if $u$ is an upper semi-continuous subsolution and $v$ is a lower semi-continuous supersolution then $\sup_{y \in \Omega} (u - v)(y) = (u-v)(x)$ for some $x \in \partial \Omega$. Also, assume the existence of an Alexandrov solution solving the prescribed Jacobian equation with continuous Dirichlet boundary data on a $G$-convex set. Then, $u$ satisfies the second boundary value condition in the sense that $G_{u} (\Omega) = \Omega '$.
\end{proposition}
\begin{proof}
The proof is similar that of Proposition~\ref{prop:genMAcase}, \textit{mutatis mutandis}.
\end{proof}

We have shown that solutions of the modified PDE satisfy the convexity constraint and, in certain circumstances, satisfy the second boundary condition. We would like to demonstrate that viscosity solutions of the modified equation are viscosity solutions of the original PDE. Then, we will see that the solutions, in fact, are identical. We approach this by demonstrating that in the case that the target set is bounded, we have that $H(x, u(x), Du(x)) < 0$ for all $x \in \Omega$. Coupled with the fact that $\lambda_{1}(x, u(x) Du(x) D^2 u(x)) >0$ for all $x \in \Omega$, we are left to conclude that $F(x, u(x), Du(x), D^2 u(x)) = 0$ for all $x \in \Omega$. Thus, in this situation, viscosity solutions of both PDEs are equivalent. For the case where the target distribution is bounded, we have the following proposition:

%\begin{proposition}
%For smooth solutions of the modified PDE~\eqref{eq:modified}, we must have $H(x, u(x), Du(x)) <0$ for all $x \in \Omega$.
%\end{proposition}

%\begin{proof}
%For smooth solutions $u$, we cannot have $F(x, Du(x), D^2u(x)) <0$ for any $x \in \Omega$. If this were the case, we would have $F(x, Du(x), D^2 u(x)) <0$ in a set of positive measure. Therefore, by the argument in Proposition~\ref{prop:smoothbvp2}, we would have:
%\begin{align}
%\int_{\Omega '} g(y)dy &= \int_{\Omega} f(x)dx \\
%&< \int_{\Omega} g(T(x)) \det(DT(x)) dx \\
%&=\int_{T(\Omega)} g(y) dy \\
%&\leq \int_{\Omega '} g(y) dy,
%\end{align}
%which is a contradiction. Thus, we must conclude that $F(x, Du(x), D^2u(x)) =0$ almost everywhere in $\Omega$. By continuity, $F(x, Du(x), D^2u(x)) =0$ in $\Omega$. Thus, in this case, we must have $H(x, u(x), Du(x)) < 0$, by the \textit{a priori} bounds on $u$ for every $x \in \Omega$. By Proposition~\ref{prop:smoothbvp2}, we have that since $T(\Omega) = \Omega '$, we have that $H(x, u(x), Du(x)) = 0$ for $x \in \partial \Omega$.
%\end{proof}

\begin{proposition}\label{prop:strictsub}
Let $\Omega '$ be bounded and let $f>0$ on $\Omega$. Then, the solution of the modified PDE for the Monge-Amp\`{e}re case satisfies $H(x, u(x), Du(x)) < 0$ for $x \in \Omega$.
\end{proposition}
\begin{proof}
Let $x_0 \in \Omega$ be a point of twice differentiability of $u$. Suppose that $H(x_0, u(x_0), Du(x_0)) = 0$. Then $g_{*}(Du(x_0)) = 0$. Let $\phi \in C^2$ be such that $u - \phi$ has a local maximum at $x_0$. Then, we have $F_{*}(x_0, u(x_0), Du(x_0), D^2 \phi(x_0)) = -g_{*}(Du(x_0)) \det D^2 \phi(x_0) + f_{*}(x_0) = f_{*}(x_0) >0$, which contradicts the fact that $u$ is a subsolution of the PDE operator $F$ at $x$. Therefore, $H(x, u(x), Du(x)) < 0$ for all points of twice differentiability of $\Omega$. Since the points of twice differentiability are dense in the points of differentiability, the operator $H$ is continuous with respect to its three arguments, and $u$ is convex, we have if $x_{k} \rightarrow x_0$, where $x_{k}$ are points of once differentiability but not twice differentiability and $x_0$ is a point of twice differentiability, we have that $u(x_k) \rightarrow u(x_0)$ by the fact that $u$ is continuous in $\Omega$ and also $Du(x_k) \rightarrow Du(x_0)$ by the continuity property of gradients of convex functions, see Proposition 2.7 of Maggi~\cite{maggi}. Thus, we can choose $k$ large enough and we conclude that for any point of once differentiability $x$ of $u$ but not twice differentiability, we also have $H(x, u(x), Du(x)) < 0$.

Let $x \in \Omega$ be a point of non-differentiability and $H(x, u(x), Du(x)) = 0$ in the viscosity sense. Then, since the super-differential of $u$ at $x$ is empty, $u$ satisfies the definition of a viscosity sub-solution at $x$ vacuously. Let $\phi \in C^2$ be such that $u - \phi$ attains a local minimum at $x$. Since $x$ is a point of non-differentiability of $u$ and $u$ is convex, the subdifferential is non-empty and also not a singleton. Since $\partial u(x)$ is convex and closed, there exists a vector $y \in \partial u (x)$ such that $H(x, u(x), y) < 0$. Therefore, choosing $\phi \in C^2$ such that $u(x) = \phi(x)$ and $D\phi(x) = y$, we have a contradiction.

%Therefore, $u$ must be a strict viscosity solution for $x \in \Omega$.

%Now, we argue by approximation that $H(x, u(x), Du(x)) = 0$ for $x \in \partial \Omega$. We use Proposition~\ref{prop:convergencesmooth} and the fact that a cutoff sequence of Brenier potentials converges if and only if its inverse Brenier potentials converge, which is Theorem 45 from Turnquist~\cite{pointwise}. Therefore, if the target measure $\nu$ has compact support, we have convergence of potentials $u_{\epsilon} \rightarrow u$. Hence, by the same argument in Proposition~\ref{prop:secondboundary}, we have that $T(\Omega) = \Omega '$. Thus, we must have $H(x, u(x), Du(x)) = 0$ for $x \in \partial \Omega$.
\end{proof}

Extending the above result to the case of $c$-concave or $G$-concave viscosity solutions is straightforward.
\begin{proposition}\label{prop:strictsubG}
Let $\Omega '$ be bounded and let $f>0$. Then, the solution of the modified PDE for the generalized Monge-Amp\`{e}re or prescribed Jacobian equation satisfies $H(x, u(x), Du(x)) < 0$ for $x \in \Omega$.
\end{proposition}
\begin{proof}
The proof is identical to that of Proposition~\ref{prop:strictsub}, \textit{mutatis mutandis}.
\end{proof}

We now prove that, in fact, $u$ is a viscosity solution of the PDE:
\begin{equation}
F(x, u(x), Du(x), D^2 u(x)).
\end{equation}

\begin{lemma}\label{lemma:Fzero}
For the modified PDE for the Monge-Amp\`{e}re equation for bounded $\Omega '$ and $f>0$ on $\Omega$, we have that $F(x, u(x), Du(x), D^2u(x)) = 0$ for all $x \in \Omega$ in the sense of viscosity solutions.
\end{lemma}
\begin{proof}
Let $x_0 \in \Omega$ be a point of twice differentiability of $u$. Then, suppose that $\lambda_{1}(D^2 u(x_0)) = 0$. This then implies that $F_{*}(x_0, u(x_0), Du(x_0), D^2 u(x_0)) = -g_{*}(Du(x_0)) \det D^2 u(x_0)) + f_{*}(x_0) = f_{*}(x_0)> 0$, so we conclude that since $H(x, u(x), Du(x)) < 0$ for all $x \in \Omega$, we have that $F_{*}(x, Du(x), D^2 u(x)) = 0$ for every point $x$ of twice differentiability.

For points of non-differentiability, if we have a test function $\phi$ such that $u - \phi$ has a local minimum at $x_0 \in \Omega$, then, $H(x_0, D\phi(x_0)) <0$ from Proposition~\ref{prop:strictsub}. Suppose that $\phi$ is such that $\lambda_{1}(D^2 \phi(x_0)) > 0$. Since $u$ is a viscosity subsolution of the modified PDE, then, this forces $F_{*}(x_0, D\phi(x_0), D^2 \phi(x_0)) \geq 0$. Now, suppose that $\phi$ is such that $\lambda_{1}(D^2 \phi(x_0)) = 0$, then $F_{*}(x, D\phi(x_0), D^2 \phi(x_0)) = f_{*}(x_0)>0$. Therefore, we conclude that $u$ is a viscosity solution of $F(x, Du(x), D^2u(x)) = 0$.

%Now, suppose that $u$ is not a viscosity solution of $F(x, u(x), Du(x), D^2 u(x)) = 0$ in $\Omega$. Since $u$ is already a viscosity subsolution, it must violate the condition for being s supersolution. Thus, there exists a $y \in \Omega$ such that there exists a $\phi \in C^2(\Omega)$ which is convex such that $u - \phi$ has a local minimum at $y$ and
%\begin{equation}\label{eq:assumption}
%F(y, D\phi(y), D^2 \phi(y)) < 0.
%\end{equation}

%Note that since $\phi$ is convex, we must have $\det D^2 \phi(y) > 0$, that is $\phi$ has no ``flat" direction. Otherwise, we would have $F(y, D \phi(y) D^2 \phi(y) = g(D\phi(y)) \det(D^2 \phi(y)) + f(y) = f(y)>0$ in contradiction to the assumption in Inequality~\eqref{eq:assumption}.

%Since $u - \phi$ has a local minimum at $y$, we define, for $\nu>0$ another function $\tilde{\phi}$ via:
%\begin{equation}
%\tilde{\phi}(x):= \phi(x) - \frac{\nu}{2}\vert y - x \vert^2. 
%\end{equation}
%For small enough $\nu>0$, we have that $u - \tilde{\phi}$ has a strict local minimum at $y$ and there exists $\theta>0$ such that
%\begin{equation}
%F(y, D\tilde{\phi}(y), D^2 \tilde{\phi}(y)) \leq -\theta
%\end{equation}

%Since $u - \tilde{\phi}$ has a strict local minimum at $y$, we can find a radius $r>0$ and a point $x_0$ of twice differentiability of $u$ such that $u(y) - \tilde{\phi}(y) > u(x) - \phi(x)$ for all $x \in B_{r}(y)$. Since points of twice differentiability are dense in $\Omega$, we know that we may choose $x_0 \in B_{r}(y)$.

\end{proof}

We have a similar result for the generalized Monge-Amp\`{e}re and prescribed Jacobian equation, whose proof we omit.

\begin{lemma}\label{lemma:Gzero}
For the modified PDE for the generalized Monge-Amp\`{e}re or prescribed Jacobian equation for bounded $\Omega '$, we have that $F(x, u(x), Du(x), D^2u(x)) = 0$ for all $x \in \Omega$.
\end{lemma}

We now conclude:
\begin{theorem}
Assuming the hypotheses of Proposition~\ref{prop:snd}. Then, a viscosity solution $u: \Omega \rightarrow \mathbb{R}$ of the modified PDE for the Monge-Amp\`{e}re equation with $\Omega '$ bounded is convex, satisfies $\partial u(\Omega) = \Omega '$ and is a viscosity solution of $F(x, Du(x), D^2 u(x)) = 0$ for $x \in \Omega$.
\end{theorem}
\begin{proof}
The conclusion follows from Proposition~\ref{prop:convex}, Proposition~\ref{prop:snd} and Lemma~\ref{lemma:Fzero}.
\end{proof}
For the generalized Monge-Amp\`{e}re equation, we have the following:
\begin{theorem}
Assuming the hypotheses of Proposition~\ref{prop:genMAcase}, then a viscosity solution $u: \Omega \rightarrow \mathbb{R}$ of the modified PDE for the generalized Monge-Amp\`{e}re equation is $c$-convex, satisfies $T_u(\Omega) = \Omega '$ and is a viscosity solution of $F(x, Du(x), D^2 u(x)) = 0$ for $x \in \Omega$.
\end{theorem}
\begin{proof}
The conclusion follows from Proposition~\ref{prop:Gconvex}, Proposition~\ref{prop:genMAcase} and Lemma~\ref{lemma:Gzero}.
\end{proof}
For the prescribed Jacobian equation, we have:
\begin{theorem}
Assuming the hypotheses of Proposition~\ref{prop:PJEcase}, then a viscosity solution $u: \Omega \rightarrow \mathbb{R}$ of the modified PDE for the PJE is $G$-convex, satisfies $G_u(\Omega) = \Omega '$ and is a viscosity solution of $F(x, Du(x), D^2 u(x)) = 0$ for $x \in \Omega$.
\end{theorem}
\begin{proof}
The conclusion follows from Proposition~\ref{prop:Gconvex}, Proposition~\ref{prop:PJEcase} and Lemma~\ref{lemma:Gzero}.
\end{proof}

For the case where $\Omega '$ is unbounded, we must assume the uniqueness of viscosity solutions (up to a determination of a constant) of the modified PDE in order to get the equivalence of solutions.

\section{Finite-Difference Discretization}\label{sec:discretization}
In this section, we identify the type of finite-difference approximation of the modified PDE in Section~\ref{sec:modified} that we will consider. The explicit construction of monotone operators is discussed more thoroughly in papers such as Hamfeldt~\cite{HamfeldtBVP2} and Hamfeldt and Turnquist~\cite{HT_OTonSphere2}. In particular, the former paper demonstrates how a discretization is done on a regular Cartesian grid and how many points should be placed on the boundary of the domain and the latter paper demonstrates how a Lax-Friedrichs-type regularization is used to achieve monotonicity even in the presence of nonlinear first-order derivative terms.

\subsection{Admissible Computational Grids}

First, we define the grid to be used for computation, which will be parametrized by a discretization parameter $h$, which will refine the computational as $h \rightarrow 0$. We define the standard Euclidean cube and then its discrete counterpart. Fix $\tilde{x} \in \Omega$.

\begin{definition}
A subset of Euclidean space $C^r := \{ y \in \mathbb{R}^n : d(y,0) \leq r \}$ for $r\geq 0$ will be called a standard Euclidean cube.
\end{definition}

\begin{definition}
A subset of Euclidean space $\mathcal{C}^{k} := \{ y \in \mathbb{Z}^n \subset \mathbb{R}^n : d(y, 0) \leq k \}$ will be called a discrete Euclidean cube.
\end{definition}
Notice that the cardinality, in terms of the counting measure, of the discrete Euclidean cube is $(2k+1)^n$ and that $0 \in \mathcal{C}^{k}$ for all $k$. Now, we fix a constant $R\geq0$ and $h>0$ such that $R = hk$ for some integer $k$. Then, in terms of $R$ and $h$, we define the set $\mathcal{C}^{R/h}$. Using this, we define the refined Euclidean cube: $hC^{R/h}$.  In order to have the diameter of the cubes increase to infinity as $h \rightarrow 0$, we let $R = K(h)$, for some non-negative function $K$ and require that $K(h) \rightarrow \infty$ as $h \rightarrow 0$. The choice of $K(h)$ is a function that determines how refined the grid becomes as the diameter of the computational grid expands in diameter to infinity.

On the truncated boundary $\Omega^h := C^{R} \cap \overline{\Omega}$, we assume that there are $\tilde{K}(h)\geq 0$ points uniformly distributed whose union we call the set $\mathcal{B}^h$. The choice $\tilde{K}$, of course is a non-negative function that satisfies $\tilde{K}(h) \rightarrow \infty$ as $h \rightarrow 0$. These considerations lead to the following definition of an admissible computational set of grids.

\begin{definition}
An admissible set of computational grids $\mathfrak{G}^h_{\tilde{x}}$ for a domain $\overline{\Omega}$ containing the point $\tilde{x} \in \Omega$ consists of indexed Cartesian grids $\mathfrak{G}^h = \{( h\mathcal{C}^{R/h} + \tilde{x}) \cap \Omega \cup \mathcal{B}^h \}_{h \in I(h)}$, where $R = K(h) \geq 0$, the index set satisfies $I(h) = (0, h_0]$ (i.e. a the limit $h \rightarrow 0$ can be taken), and $h_0>0$. We finally require that $K(h), \tilde{K}(h) \rightarrow \infty$ as $h \rightarrow 0$.
\end{definition}

\subsection{Grid Functions and Interpolation}

%We introduce the approximation schemes and properties of such schemes that will allows us to construct a convergence proof. First, for a domain $\Omega$, we define a grid $\mathcal{G}^h \subset \Omega$, which is a finite set. The discretization parameter $h>0$ is defined as $h:= \sup_{x \in \mathcal{G}^h} \inf_{x, y \in \mathcal{G}^h} \vert x - y \vert$. The discretization parameter $h$ is used in the notation for the grid $\mathcal{G}^h$ with the intention of showing that grids are ``refined" as $h \rightarrow 0$. In all of our convergence results, we will be taking $h \rightarrow 0$, so we assume that our grid has sufficient regularity to guarantee this. For the sake of discussion, we will actually be implementing numerical schemes on ``nice" domains like a rectangle in $\mathbb{R}^2$. So, even though the closed set $\Omega$ is not specified, it is not anything too pathological. Also, for the purposes of notation and arguments, it is convenient to impose the restriction that if $h_1 < h_2$, we have $\mathcal{G}^{h_2} \subset \mathcal{G}^{h_1}$. This assumption will allow us to ``keep track" of grid points as the grid is refined. Because we choose this assumption, it is convenient for a sequence of grids $\{ \mathcal{G}^{h_{k}} \}$ to define the master grid $\mathcal{G} = \cup_{k} \mathcal{G}^{h_{k}}$.
\begin{definition}
For an admissible computational grid $\mathcal{G}^h \in \mathfrak{G}^{h}_{\tilde{x}}$, we define a grid function $u^h:\mathcal{G}^h \rightarrow \mathbb{R}$.
\end{definition}

We will almost always work interchangeably between a grid function $u^h$ and its piecewise linear interpolant $u^h$, which we denote the same way unless it causes confusion.

We will require restrictions on the admissible computational grid (specifically restrictions on the computational points on the boundary), which prohibit ``thin rectangles". The same hypotheses for the same reason are required in Hypthesis 7 in Hamfeldt and Turnquist~\cite{HT_OTonSphere}.
\begin{hypothesis}\label{hyp:grid}
For each $\mathcal{G}^h \in \mathfrak{G}^h_{\tilde{x}}$, there exists a sequence of triangularizations $\{ T_{h} \}_{h}$ where $T^h$ of $\mathcal{G}^h$ such that $\max_{t \in T^h} \text{diam}(t) \rightarrow 0$ as $h \rightarrow 0$ and there exists a uniform constant $\gamma < \pi$ such that whenever $\theta$ is an interior angle of any triangle $t \in T^h$, then $\theta \leq \gamma$.
\end{hypothesis}
As is proved in Lemma 14 of Hamfeldt and Turnquist~\cite{HT_OTonSphere}, this allows to guarantee local Lipschitz control on the intepolated grid function given that the grid function has a discrete Lipschitz control.

\begin{proposition}\label{prop:triangularize}
Let $\mathcal{G}^h \in \mathfrak{G}^h_{\tilde{x}}$ satisfy Hypothesis~\ref{hyp:grid}. Let $u^h :\mathcal{G}^h \rightarrow \mathbb{R}$ be such that $\vert u^h(x) - u^h(y) \vert \leq L\vert x - y \vert$ for every $y,z \in \mathcal{G}^h \cap B_{R}(z)$ for some $L>0$, $R>0$ and $x \in \mathcal{G}^h$. Then, for every $\mathcal{G}^h$ and every $\epsilon>0$, we have the existence of a sequence of triangularizations $\{ T^h \}_{h}$, such that the piecewise linear interpolation of $u^h$ onto $T^h$, which we denote here as $\overline{u}^h$, satisfies $\vert \overline{u}^h(x) - \overline{u}^h(y) \vert \leq \tilde{L} \vert x - y \vert$, for $x, y \in \Omega \cap \overline{B}_{R - \epsilon}(z)$ where $L \leq \tilde{L}<\infty$, and all $h>0$ small enough.
\end{proposition}

\begin{proof}
We omit some of the details of this proof. As mentioned above, the fact that Lipschitz control on the grid function translates to Lipschitz control on the piecewise linear interpolant assuming Hypothesis~\ref{hyp:grid} follows from the argument in Hamfeldt and Turnquist~\cite{HT_OTonSphere} (although here we are in $\mathbb{R}^n$). The Lipschitz constant is enlarged slightly, due to the shapes of the triangles and its value depends on $\gamma$. Since we are given information about the grid function on a discrete point of grids, the truncated grid $\mathcal{G}^h \cap B_{R}(z)$ is contained inside $B_{R}(z) \cap \Omega$. For small enough $h$ and by the assumptions on the triangularization, $B_{R - \epsilon}(z) \subset \text{conv}(\mathcal{G}^h \cap B_{R}(z))$. Therefore, a Lipschitz bound on the grid function on $\mathcal{G}^h \cap B_{R}(z)$ thus translates to a slightly larger Lipschitz bound for the interpolated grid function on $B_{R- \epsilon}(z) \cap \Omega$.

%The Lipschitz estimate can be extended to points $x, y \in \overline{B}_{R - \epsilon}(0)$ by finding a path between $x$ and $y$ along the edges of the triangles in the triangulation. Then, since for any $\epsilon>0$, and small enough $h>0$ the interpolated function $\overline{u}^h$ in $\overline{B}_{R - \epsilon}(0)$ is completely determined at each point. Thus, we readily see that the bound holds overall.
\end{proof}

\subsection{Monotone Discretization}

Given $\mathcal{G}^h \in \mathfrak{G}^h_{\tilde{x}}$, the grid function $u^h: \mathcal{G}^h \rightarrow \mathbb{R}$ will solve a system of $N$ nonlinear algebraic equations, where $N$ is the cardinality of $\mathcal{G}^h$. For a fixed admissible grid $\mathcal{G}^h$, the computational points are indexed via a bijective indexing function $I^h: \mathcal{G}^h \rightarrow \{1, \dots, \vert \mathcal{G}^h \vert \}$. We  call a point $x_i$ if $I^h(x_i) = i$.

The equations grid functions will solve will be denoted as:
\begin{equation}\label{eq:longhand}
G^h(x_i, u^h(x_i), u^h(x_i) - u^h(x_{i_1}), \dots, u^h(x_i) - u^h(x_{i_{k_{i}}})) =0,
\end{equation}
where $x_i \in \mathcal{G}^h$ and we define $\mathcal{N}(i) = \{i_{j} \}_{j = 1, \dots, k_{i}}$ are a list of indices such that $\mathcal{N}(i) \subset \{1, \dots, N \}$ and $x_{j} \in \mathcal{G}^h$ for all $j \in \mathcal{N}_i$ for all $i=1, \dots, N$. These are ``neighboring" indices used in the computation of the value of the grid function $u^h$ at $x_i$. We will often use the following shorthand version of Equation~\eqref{eq:longhand}:
\begin{equation}
G^h(x_i, u^h(x_i), u^h(x_i) - u^h(x_j) \vert_{j \in \mathcal{N}(i)}) =0,
\end{equation}
or
\begin{equation}\label{eq:shortform}
G^h(x_i, u^h(x_i), u^h(x_i) - u^h(\cdot)) =0,
\end{equation}
or even the abbreviated:
\begin{equation}
G^h_{i}[u^h] =0.
\end{equation}
We will also occasionally write $F^h_{i}[\phi(x_i)]$, where $\phi: \Omega \rightarrow \mathbb{R}$ with the understanding that even though $\phi$ is not a grid function \textit{per se}, we restrict $\phi$ to $\mathcal{G}^h$ thus defining a new grid function $\tilde{\phi} := \phi(x) \vert_{x \in \mathcal{G}^h}$. Thus, the notation $G^h_{i}[\phi]$ really means $G^h_{i}[\tilde{\phi}]$, however, again we will often commit the peccadillo of referring to a grid function and its interpolant with the same notation.

%The hope is that a grid function satisfying $F^h[u^h (x_i)] = 0$ for all $i$ will satisfy $u^h \rightarrow u$ as $h \rightarrow 0$ in the sense that for any sequence of grids and any master grid $\mathcal{G}$, the values $u^h(x_i) \rightarrow u(x_i)$ for any $x_i \in \mathcal{G}$.

In order to hope for convergence, we need the approximation scheme $G^h$ to ``mimic" the PDE, i.e. we desire the discrete scheme to be consistent. In an intuitive sense, for $x \in \overline{\Omega}$, we want the discrete operator evaluated on a smooth function at $x_i$ approaching $x$ to equal the PDE operator evaluated at $x$ on the same smooth function plus some small vanishing error as $h \rightarrow 0$. Since limits may not exist in the weakest cases, we define consistency in terms of limits inferior and superior.
\begin{definition}
The approximation operator $G^h$ is consistent with the PDE operator $G$ if for any $\phi \in C^2(\overline{\Omega})$ and any $x \in \Omega$, we have:
\begin{align}
\limsup_{h \rightarrow 0, z \in \mathcal{G}^h \rightarrow x} G^h(z, \phi(z) - \phi(\cdot )) &\leq G_{*}(x, \phi(x), D\phi(x), D^2 \phi(x)), \\
\liminf_{h \rightarrow 0, z \in \mathcal{G}^h \rightarrow x} G^h(z, \phi(z) - \phi(\cdot )) &\geq G^{*}(x, \phi(x), D\phi(x), D^2 \phi(x)).
\end{align}
\end{definition}

In order to mimic the well-known compactness under limits property of viscosity solutions (see Section 6 of the ``User's Guide"~\cite{CIL}), we impose that the discretization is monotone.
\begin{definition}
The discrete operator $G^h(x_i, u^h(x_i), u^h(x_i) - u^h(\cdot))$ is monotone if it is a non-increasing function of its last argument for all $i \in \{1, \dots, N\}$.
\end{definition}

Finally, we have what we call a proper scheme. This assumption is not necessary, but we find it convenient for our purposes.

\begin{definition}
The discrete operator $G^h(x_i, u^h(x_i), u^h(x_i) - u^h(\cdot))$ is proper if it is a strictly increasing function of its second argument.
\end{definition}

Probably the most important property of proper schemes is that the discrete $N$ equations have a unique solution, a result shown in Oberman~\cite{ObermanSINUM}.
\begin{proposition}
There exists a unique grid function $u^h$ such that $G^h_{i}[u^h]=0$ for all $i \in \{1, \dots, N\}$, if $G^h$ is monotone and proper.
\end{proposition}
\begin{remark}
Of course, we require a further refinement on the choice of an admissible grid in order to make sure that we can construct a monotone finite-difference discretization. Again, we refer to Hamfeldt~\cite{HamfeldtBVP2} and Hamfeldt and Turnquist~\cite{HT_OTonSphere2} for more details, and omit this exposition here.
\end{remark}

\subsection{Stability of Proper Scheme}

In order to ensure that our discretization is proper, it will be of the form:
\begin{equation}
G^h_{i}[u^h] + \epsilon^h u^h(x_i) = 0,
\end{equation}
Since $\tilde{x} \in \mathcal{G}^h$ for any $\mathcal{G}^h \in \mathfrak{G}^h$, let $i = 0$ be the index for which $x_0 = \tilde{x}$. Let $u_0 \in \mathbb{R}$ be a value that \textit{a priori} our solution is assumed to attain. Then, we choose $G^h_{0}[u^h] + \epsilon^h u^h(x_0) = u_0$. For small enough $\epsilon^h$, this is monotone.

We need to verify that the local Lipschitz control still holds true even after the introduction of the second term which makes the scheme proper. This will be true if $u^h(x_i)$ remains bounded as $h \rightarrow 0$ for every point $x_i$. Since $u^h(0) = 0$, in fact, the grid function is still locally Lipschitz even after the introduction of the term that makes the scheme proper. This is the substance of the following lemma. In order to introduce this lemma, we have to be a little more precise about the discretization.
\begin{definition}
Let $\mathcal{G}^h$ be an admissible grid and let $x \in \mathcal{G}^h$. Then, we say $x$ is an interior point of $\mathcal{G}^h$ if the points $x \pm h e_{i} \in \mathcal{G}^h$ for $i=1, \dots, n$, where $e_{i}$ is the $i$th unit coordinate vector.
\end{definition}
For interior points $x \in \mathcal{G}^h$, based on the ideas from Oberman~\cite{ObermanSINUM} we have the following simple discretization for the absolute value of the coordinate derivatives:
\begin{equation}
\vert D^{h}_{i} v(x) \vert = \frac{1}{h} \max \{v(x) - v(x-he_{i}), v(x) - v(x+he_{i}), 0 \}.
\end{equation}

\begin{lemma}\label{lem:bounded}
The grid function $u^h$ solving $G^h_{i}[u^h] + \epsilon^h u^h(x_i) = 0$ for all $i$ is locally bounded for interior points $x$.
\end{lemma}
\begin{proof}
Let $x$ be an interior point. Then, by the definition of $G^h$, if $\vert x \vert < R$, then we have:
\begin{equation}
\frac{1}{h} \max \{u^h(x) - u^h(x-he_{i}), u^h(x) - u^h(x+he_{i}), 0 \} \leq L - \epsilon^h u^h(x),
\end{equation}
for all $i=1, \dots, n$. Hence, readily derive the upper bound:
\begin{equation}
u^h(x) \leq \frac{1}{1+h\epsilon^h} \left( Lh + u^h(x - he_{i}) \right).
\end{equation}
For small enough $h>0$, we also have the inequality:
\begin{equation}
\frac{1}{h} \max \{u^h(x-he_{i}) - u^h(x-2he_{i}), u^h(x-he_{i}) - u^h(x), 0 \} \leq L - \epsilon^h u^h(x-he_{i}),
\end{equation}
which we use to derive the lower bound;
\begin{equation}
(1 + h\epsilon^h)(u^h(x - he_{i})) - Lh \leq u^h(x).
\end{equation}
Applying the same procedure to $u^h(x + he_{i})$, we derive the overall bound:
\begin{equation}
\vert u^h(x) \vert \leq (1 + h \epsilon^h) \left( Lh + \vert u^h(x \pm h e_{i}) \vert \right).
\end{equation}
This can be used to bound $u^h(x)$ for any $x$ satisfying $\vert x \vert < R$ using the fact that $u^h(0) = 0$. A routine computation shows that:
\begin{equation}
\vert u(jhe_{i}) \vert \leq \frac{L(1+ h \epsilon^h)}{\epsilon^h} \left( \left( 1 + h \epsilon^h \right)^{j-1} - 1 \right).
\end{equation}
A rough estimate of the number of coordinate steps needed to get to $x$, where $\vert x \vert < R$ is the next integer larger than $n \Vert x \Vert_{\infty} /h \leq n \vert x \vert / h$. Therefore, we have:
\begin{equation}
\vert u^h(x) \vert \leq \frac{L(1+ h \epsilon^h)}{\epsilon^h} \left( \left( 1 + h \epsilon^h \right)^{nR/h} - 1 \right).
\end{equation}
The goal is to simply show that this quantity is $\mathcal{O}(1)$ as $h \rightarrow 0$. We compute that:
\begin{equation}
\log \left( 1 + h \epsilon^h \right)^{n R/h} = \frac{nR}{h} \left( h \epsilon^h + \mathcal{O}((h \epsilon^h)^2) \right),
\end{equation}
and so, we get
\begin{align}
\vert u^h(x) \vert &\leq \frac{L(1+ h \epsilon^h)}{\epsilon^h} \left((1 + \mathcal{O}(h (\epsilon^h)^2))e^{nR\epsilon^h} - 1 \right) \\
&= \frac{L(1+ h \epsilon^h)}{\epsilon^h}( nR \epsilon^h + \mathcal{O}((\epsilon^h)^2)) \\
&= LnR + \mathcal{O}(\epsilon^h),
\end{align}
as $h \rightarrow 0$.
\end{proof}

We immediately have the following corollary:
\begin{corollary}\label{cor:gridfunctionlip}
The interpolated grid function $\overline{u}^h$ is locally Lipschitz for $x \in \Omega$.
\end{corollary}
\begin{proof}
For small enough $h>0$, any point $x \in \Omega$ is contained in a triangle $t \in T^h$ of an admissible grid $\mathcal{G}^h$ such that the vertices of the triangle $t$ are all interior points of $\mathcal{G}^h$. Since $u^h(x)$ is bounded for any interior point, arguing as in Lemma~\ref{lem:bounded}, we see that:
\begin{equation}
\frac{1}{h} \left( u^h(x) - u^h(x \pm h e_{i}) \right) \leq L - \epsilon^h u^h(x),
\end{equation}
and
\begin{equation}
\frac{1}{h} \left( u^h(x \pm h e_{i}) - u^h(x) \right) \leq L - \epsilon^h u^h(x \pm h e_{i}),
\end{equation}
and thus, by Lemma~\ref{lem:bounded},
\begin{equation}
\frac{\vert u^h(x) - u^h(x \pm h e_{i}) \vert}{h} \leq L + \epsilon^h LnR.
\end{equation}
Since the Lipschitz constant and boundedness of $\overline{u}^h$ is controlled by $u^h$, as proved in Proposition~\ref{prop:triangularize}, these estimates show that $\overline{u}^h$ is bounded and locally Lipschitz for $x \in \Omega$.
\end{proof}

\section{Convergence Theorem}\label{sec:convergence}
%\begin{lemma}\label{lemma:existence}
%Let $\mathcal{G}^h \in \mathfrak{G}^h$, where $\mathfrak{G}^h$ is an admissible set of computational grids for $\Omega$. Then, there exists a function $u^h: \mathbb{R}^n \rightarrow \mathbb{R}$ for each $h>0$ solving $G^h[u^h] = 0$ on $\mathcal{G}^h$ such that $u^h(0) = 0$.
%\end{lemma}
%\begin{proof}
%By the definition of $\mathcal{G}^h$, we have that $0 \in \mathcal{G}^h$. For a fixed $h>0$, the existence of a a unique grid function $v^h$ such that $G^h[v^h] = 0$ follows from Oberman~\cite{ObermanSINUM}, since the scheme is proper. Then, defining a grid function $u^h = v^h - v^h(0)$, we have that $u^h(0) = 0$. We then perform $n$-linear interpolation over the regular Cartesian grid to get the existence of such a function.
%\end{proof}
%\begin{remark}
%Even though it is abuse of notation, we label the grid function $u^h$ and the interpolated function $u^h$ the same, unless there is a possibility for confusion.
%\end{remark}

In this section, we make the following assumption:
\begin{hypothesis}\label{hyp:1visc}
There exists a point $x_0 \in \Omega$ and a value $u_0 \in \mathbb{R}$ such that there exists a unique viscosity solution of our desired elliptic PDE $u$ satisfying $u(x_0) = u_0$.
\end{hypothesis}
\begin{remark}
Here we discuss when Hypothesis~\ref{hyp:1visc} applies. Under appropriate conditions outlined in Section~\ref{sec:PDEs}, for the Monge-Amp\`{e}re equation, this is true for any $x_0 \in \Omega$ and any $u_0 \in \mathbb{R}$. Specifically, if $\partial \Omega$ has measure zero (in particular if $\Omega$ is convex), $\Omega '$ is convex, and $f$ is lower semi-continuous and $g$ is upper semi-continuous, then we have that there exists a unique continuous viscosity solution of the modified PDE satisfying $u(\tilde{x}) = u_0$ coinciding with the Brenier solution.

For the generalized Monge-Amp\`{e}re equation and prescribed Jacobian equation, due to the relative paucity of results in the literature, we must restrict $\Omega$ to be bounded. The set $\Omega '$ must satisfy a geometric condition and the generating function must satisfy many technical assumptions (see Theorem 1.1 of Jiang~\cite{jiang}). If, in addition, $f$ is lower semi-continuous, and $g$ is upper semi-continuous. Then, we have a unique viscosity solution $u$ for $x_0 \in \Omega$ and any $u_0 \in \mathbb{R}$ for the generalized Monge-Amp\`{e}re equation. This result could be strengthened if it can be proved that Brenier solutions are Alexandrov solutions for the generalized Monge-Amp\`{e}re equation for both unbounded source and target domains a l\`{a} Cordero-Erasquin and Figalli~\cite{cef}.

For the prescribed Jacobian equation, with the same assumptions as above, but, in addition, assuming the assumptions of Theorem 3.5 in the thesis of Rankin~\cite{rankinthesis}, we can get that we have a unique viscosity solution $u$ for $x_0 \in \Omega$ and any $u_0 \in \mathbb{R}$. This result is more restrictive since it is not generally true that solutions of generated Jacobian equations are unique simply up to additive constants.
\end{remark}

We begin with showing that if $u^h$ converges uniformly to a continuous function $U$ on a compact set, then $U$ is a viscosity solution on that compact set.

\begin{lemma}\label{lemma:barlessouganidis}
Let $u^h$ solve $G^h[u^h] = 0$ and $u^h \rightarrow U$ uniformly on the closure of a bounded, open set $\mathcal{O} \subset \mathbb{R}^n$ where $U$ is continuous and locally bounded. Then, $U$ is a viscosity solution of $G$ on any open subset of $\mathcal{O}$.
\end{lemma}
\begin{proof}
This result follows from the same argument in Hamfeldt and Turnquist~\cite{HT_OTonSphere}. The fact that it is a viscosity solution on subsets follows from Proposition 2.4 in Koike~\cite{koike}. For the sake of exposition, we repeat the argument here with some minor changes due to the context of the problem at hand.

First, we show that $U$ is a viscosity subsolution. Fix $\phi \in C^2(\mathcal{O})$ and let $x \in \mathcal{O}$ be a point at which $U - \phi$ assumes a strict local maximum and $U(x) = \phi(x)$. Let $\{ y_h \}_{h}$ be such that $u^h(y_{h}) - \phi(y_{h}) = \sup_{\overline{\mathcal{O}}\cap \mathcal{G}^h} u^h(x) - \phi(x)$. Then, for any sequence $\{ y_{h_{n}} \}$, we may assume, upon possible extraction of a subsequence, that $y_{h_{n}} \rightarrow z \in \overline{\mathcal{O}}$ and hence $\lim_{n \rightarrow \infty} u^{h_{n}}(y_{h_{n}}) = U(z)$. Now, by the continuity of $U$, we have:
\begin{align}
0 = U(x) - \phi(x) &= \lim_{n \rightarrow \infty} u^{h_{n}}(x) - \phi(x) \\
&\leq \lim_{n \rightarrow \infty} u^{h_{n}}(y_{h_{n}}) - \phi(y_{h_{n}}) \\
&= U(z) - \phi(z).
\end{align}
Since $x$ is assumed to be a strict local maximum, it then follows that $z = x$. Thus, we conclude that $y_h \rightarrow x$ as $h \rightarrow 0$. We have $u^{h_{n}}(y_{h_{n}}) - u^{h_{n}}(z) \geq \phi(y_{h_{n}}) - \phi(z)$ for any $z \in \overline{\mathcal{O}} \cap \mathcal{G}^h$. Therefore, by the monotonicity of $G^h$, we have $0 = G^h(y_{h_{n}}, u^{h_{n}}(y_{h_{n}}) - u^{h_{n}}(\cdot)) \geq G^h(y_{h_{n}}, \phi(y_{h_{n}}) - \phi(\cdot))$. Thus,
\begin{align}
0 &\geq \liminf_{n \rightarrow \infty} G^h(y_{h_{n}}, \phi(y_{h_{n}}) - \phi(\cdot)) \\
&\geq G_{*}(x, D\phi(x), D^2 \phi(x)),
\end{align}
so $U$ is a viscosity subsolution. The same argument shows that $U$ is a viscosity supersolution, concluding the proof.

\end{proof}

With this results established, we move on to the convergence theorem.

\begin{theorem}
Let $\{ u^h \}$ solve $G^h_{i}[u^h] + \epsilon^h u^h(x_i)= 0$ for all $i$. Assuming Hypothesis~\ref{hyp:1visc}, then $u^h$ converges locally uniformly to the unique viscosity solution $u$ of $G(x, Du(x), D^2 u(x)) = 0$ satisfying $u(x_0) = u_0$.
\end{theorem}
\begin{proof}
Fix a sequence $\{ u^h \}$. This sequence is equicontinuous and uniformly bounded on any compact subset $K \subset \Omega$, by Lemma~\ref{lem:bounded} and Corollary~\ref{cor:gridfunctionlip}.

Fx a sequence $\{ r_{k} \}_{k \geq 1}$, where $r_k$ are strictly increasing and $r_k \rightarrow \infty$ as $k \rightarrow \infty$. Define $\Omega_{r} := \Omega \cap B_{r}(0)$. Then, define a sequence of sets $\{K_{k}\}_{k \geq k_0}$ by:
\begin{equation}
K_{k} :=\{ x \in \Omega_{r_{k}} : \text{dist}(\partial \Omega_{r_{k}}, x) \geq 1/k\}.
\end{equation} 
Then, we have that $K_{k}$ are compact sets and $\cup_{k} K_{k} = \Omega$. Since the sequence $\{ u^h \}$ is equicontinuous and bounded on each $K_{k}$, there exists a subsequence, which we also write as $\{ u^h \}$, via the Arzel\`{a}-Ascoli theorem, such that $u^h \rightarrow U_{r_{1}}$, which is a uniformly continuous function on $K_{1}$. By Lemma~\ref{lemma:barlessouganidis}, $U_{r_{1}}$ is a continuous viscosity solution of $G$ on $\text{int}(K_{1})$.

For $k=2$, we further extract a subsequence to get a uniformly continuous function $U_{r_{2}}$ on $K_2$, where by design $U_{r_{2}} = U_{r_{1}}$ on $K_1$ by design. Arguing the same way as above, we get that $U_{r_{2}}$ is a uniformly continuous viscosity solution of $G$ on $\text{int}(K_2)$. Continuing this process for all $k$, since the limit as $k \rightarrow \infty$ of $U_k(x)$ exists for each $x \in \overline{\Omega}$ since for each $x \in \overline{\Omega}$ we have that there exists a $k_0$ such that for all $k \geq k_0$ we have $U_{k}(x) = U_{k_{0}}$, we define:
\begin{equation}
U = \lim_{k \rightarrow \infty} U_{r_{k}}.
\end{equation}
%By the stability of viscosity solutions under limits, see, Proposition 4.8 in Koike~\cite{koike} or Section 6 in the User's Guide, with Remarks~\cite{CIL} we have that
By construction, $U$ is a continuous viscosity solution of $G$ on $\Omega$, satisfying $U(x_0) = u_0$. Since by Hypothesis~\ref{hyp:1visc} there is only one such viscosity solution, we conclude that $U$ is the unique viscosity solution. The convergence is locally uniform since it is uniform on every compact subset by the Arzel\`{a}-Ascoli theorem.

Finally, since every sequence $\{ u^h \}$ contains a convergent subsequence to the same function, we then conclude that $u^h \rightarrow u$ as $h \rightarrow 0$.
\end{proof}

\section{Conclusion}\label{sec:conclusion}
For a large class of prescribed Jacobian equations on possibly unbounded subsets of Euclidean space, we have established the elements required for a convergence framework for monotone finite-difference schemes. Consistency and monotonicity of the discretization is of course required in this approach. Instead of the usual $L^{\infty}$-stability assumptions for such schemes, we show that a local Lipschitz stability is sufficient. This local Lipschitz control, as well as other nonlocal constraints on the solution of the PDE are built directly into the discretization at each point. We also fix the solution at a point $\tilde{x} \in \Omega$ where the solution takes on an \textit{a priori} known value satisfied by the solution of the PDE. This value is rather trivial in the case of the Monge-Amp\`{e}re equation and the generalized Monge-Amp\`{e}re equation as solutions to such equations merely differ by an additive constant, but settles the non-uniqueness issue for solutions of some prescribed Jacobian equations. The resulting consistent, stable, and monotone discretization is consistent with a modified PDE where the nonlocal constraints are likewise built directly into the (degenerate) elliptic PDE via a maximum operator. Equivalence for smooth solutions of such a PDE with smooth solutions of the original PDE are established. In some cases (unbounded source domain and bounded target domain for the Monge-Amp\`{e}re equation), the equivalence for viscosity solutions is full established. In other cases, relative lack of results in the literature prevent the establishment of fully rigorous equivalence. However, under the assumption that the modified PDE has a unique solution, fully rigorous equivalence is established for viscosity solutions under a broad range of situations. For certain cases, the equivalence of Brenier solutions and viscosity solutions is shown. This allows for \textit{a priori} explicit local Lipschitz estimates for Brenier solutions (potential functions) to be used in designing such locally Lipschitz stable schemes, and some representative such computations are done in the appendix. Importantly, local H\"{o}lder continuous bounds are shown to be able to be converted into local Lipschitz bounds, allowing for such explicit bounds to be done for the case where potentially both the source and target domains are unbounded. Such PDEs are known to have many varied applications, due to the fact that the solutions of such PDEs are solutions of optimal transport problems. However, more generally, we have presented applications of such PDEs to freeform optics and stable matching problems in economics, that lack an optimal transport formulation, but still can be expressed as solutions to certain prescribed Jacobian equations.

\bigskip

\textbf{Acknowledgment}: The author acknowledges the support of the Beijing Natural Science Foundation BJNSF ISP and would also like to acknowledge that this field of research and the problem of solving on unbounded domains was introduced to the author by Brittany Hamfeldt.

\bigskip

\textbf{Usage of AI Statement}: There was no usage of AI in the preparation of this manuscript.

\bibliographystyle{plain}
\bibliography{Unbounded}

{\appendix
\section{Local Lipschitz Solutions}\label{app:lipschitz}

In this appendix, our objective is to present or derive explicit local Lipschitz bounds for potential functions over a wide variety of problems to motivate the possibility of using explicit bounds in the construction of the Hamilton defining function. In Section~\ref{sec:locallyLipschitz}, we have the general result that all such potential functions are locally Lipschitz. However, in the absence of explicit bounds this result has limited practical use for numerical methods. In this section, we also derive many local H\"{o}lder continuous bounds for potential functions, which, as we show, can be converted to explicit local Lipschitz bounds in Section~\ref{sec:HolderLipschitz}. By explicit, we mean that the local Lipschitz bounds can be determined by elements of the problem.

By ``local Lipschitz bounds" in $\Omega$ for a convex, or semi-concave function $u$, we mean a bound of the type:
\begin{equation}
\vert \nabla u(x) \vert \leq \hat{L}(x),
\end{equation}
for every point $x \in \Omega$ where $u$ is differentiable and for a bounded function $\hat{L}: \Omega \rightarrow \mathbb{R}$. For the functions that concern us, such a local Lipschitz bound is true almost everywhere on $\Omega$. This will then imply a Lipschitz bound for $u$ on any compact subset of $\Omega$.

\subsection{Local Lipschitz Guarantees}\label{sec:locallyLipschitz}

For all the cases of interest in this manuscript, the potential functions are either convex or semi-concave and hence locally Lipschitz on their essential domains. However, even though this statement is interesting, without explicit bounds the fact will be generally useless for our convergence framework. The purpose of presenting this proposition, however, is to convince the reader that most relevant optimal transport problems result in a potential function which is locally Lipschitz. The optimal transport case with quadratic cost function follows immediately from the Brenier-McCann theorem~\ref{thm:BM}. The more general cost function case is as follows:
\begin{proposition}
Let $\mu$ not give mass to sets of dimension at most $(n-1)$ in $\mathbb{R}^n$. For $c: \mathbb{R}^n \times \mathbb{R}^n \rightarrow \mathbb{R}$ satisfying Hypotheses~\ref{hyp:c}, bounded below, $c$ be locally semi-convex with respect to both of its variables separately, and satisfy condition $H\infty$ in Chapter 10 of Villani~\cite{villani2} and let $\partial \Omega$ have dimension at most $n-1$, then the potential function is locally Lipschitz on $\Omega$.
\end{proposition}
\begin{proof}
The proof follows via Theorems 10.26 and 10.28 in Villani~\cite{villani2} that the potential function $u$ is locally Lipschitz on $\Omega$.
\end{proof}

We have the similar results for the prescribed Jacobian equation, see Trudinger~\cite{Trudinger_GJE}, for example.

\subsection{Target Measure Has Bounded Support}

For the remainder of this section, let $D_{u} \subset \Omega$ denote the set of differentiable points of $u$ in $\Omega$.

The only case where the potential function is globally Lipschitz is the case where the cost function is quadratic and the target measure has bounded support.

\begin{proposition}
For the quadratic cost function $c(x,y) = \vert x - y \vert^2$ and when the target measure has bounded support, we have that the potential function $u$ satisfies:
\begin{equation}
\vert \nabla u(x) \vert \leq \tilde{R}
\end{equation}
where $\tilde{R} := \sup_{x \in \Omega '} \vert x \vert$ for $x \in D_{u}$.
\end{proposition}
\begin{proof}
This is a well-known result, following as a corollary of the Brenier-McCann theorem, see~\cite{maggi}, for example. We refer to Lemma 44 of Turnquist~\cite{pointwise} for the derivation of the specific bound.
\end{proof}

For other cost functions, if the target measure has bounded support, we can immediately derive local Lipschitz guarantees. The simplest way to achieve this is to assume that the cost function depends only on the distance $\vert x - y \vert$, thereby implying a direct functional relationship between the magnitude of the gradient and $\vert x - T(x) \vert$.

\begin{proposition}\label{prop:gencosttargetbounded}
Suppose that $\text{diam}(\Omega') <\infty$ and $c(x,y) = h(\vert x - y \vert)$ for a differentiable function $h$, where $h'$ is an increasing, non-negative function. Then,
\begin{equation}
\vert \nabla u(x) \vert \leq h'(\vert x - x_0 \vert + \text{diam}(\Omega ')),
\end{equation}
for $x \in D_{u}$, where $x_0 \in \Omega '$.
\end{proposition}
\begin{proof}
We have that $\vert \nabla u(x) \vert = h'(\vert x - T(x) \vert)$ almost everywhere by optimality. Thus, since
\begin{align}
\vert x - T(x) \vert &\leq \vert x - x_0 \vert + \vert x_0 - T(x) \vert \\
&\leq \vert x - x_0 \vert + \text{diam}(\Omega '),
\end{align}
for any $x_0 \in \Omega '$, we have the result.
\end{proof}
\begin{remark}
This can, of course, be generalized to anisotropic cost functions in an obvious way, but we choose to omit the result since it is a relatively trivial generalization of the preceding proposition.
\end{remark}

\subsection{Global H\"{o}lder Continuity When the Source Measure Has Compact Support}

In Delalande and M\'{e}rigot~\cite{merigot1}, the authors show that under some assumptions for the quadratic cost the potential function is H\"{o}lder continuous, a result which appeared earlier in Berman and Berndtsson~\cite{BermanBerndtsson}.
\begin{proposition}
Let $\mu$ have compact support and let its density function be strictly bounded away from zero by a constant $m_{\mu}>0$. Let there exist an integer $p>0$ such that $\nu$ has $p$th finite moment, and define $M_{p}$ as the constant such that $\int_{\Omega '} \vert x \vert^{p} d\nu(x) \leq M_{p}$. Let $c(x,y) = d(x,y)^2$. Finally, let $p>n$. Then, the potential function $u$ is H\"{o}lder continuous, that is $u \in C^{1 - \frac{n}{p-s}}(\overline{\Omega})$.
\end{proposition}

This result can be generalized to other cost functions by noting that the gradient of the potential function can be directly related, via the cost function to the quantity $\vert x - T(x) \vert$ by assuming that the cost function can be written as $c(x,y) = h(\vert x - y \vert)$. Thus, we extend the above result as follows:

\begin{proposition}\label{prop:mubounded}
Let $\mu$ have compact support and let its density function be strictly bounded away from zero by a constant $m_{\mu}>0$ and without loss of generality, let $0 \in \Omega$. Let there exist an integer $p>0$ such that $\nu$ has $p$th finite moment, and define $M_{p}$ as the constant such that $\int_{\Omega '} \vert x \vert^{p} d\nu(x) \leq M_{p}$. Let $c(x,y) = H(d(x,y))$, where $H$ is twice differentiable and $H'$ is strictly increasing, $H(0)$ is finite, and let there exist a real number $s>0$ and a constant $C>0$ such that $\lim_{r \rightarrow \infty} H'(r)/r^{s} < C$. Finally, let $p/s>n$. Then, the potential function $u$ is H\"{o}lder continuous, that is $u \in C^{1 - \frac{ns}{p}}(\Omega)$.
\end{proposition}
\begin{proof}
Let $T$ be the optimal transport map between $\mu$ and $\nu$. First, we bound the $L^{p}$ norm of the quantity $d(x,T(x))$.
\begin{align}
\int_{\Omega} d(x,T(x))^{p} dx &\leq \frac{1}{m_{\mu}} \int_{\Omega} d(x,T(x))^{p} d\mu(x) \\
&\leq \frac{1}{m_{\mu}} \int_{\Omega} (\vert x \vert + \vert T(x) \vert)^{p} d\mu(x) \\
&\leq \frac{1}{m_{\mu}}\int_{\Omega} \sum_{i=0}^{p} C^{p}_{i} \text{diam}(\Omega)^{i} \vert T(x) \vert^{p-i} d\mu(x) \\
&= \frac{1}{m_{\mu}}\int_{\Omega} \sum_{i=0}^{p} C^{p}_{i} \text{diam}(\Omega)^{i} \vert y \vert^{p-i} d\mu(x) \\
&\leq \frac{C'(\text{diam}(\Omega ), M_{p})}{m_{\mu}},
\end{align}
for a constant $C' = C'(\text{diam}(\Omega ), M_{p})>0$ which can be explicitly computed. We now show that the $L^{p}$ bound on $d(x,T(x))$ controls the $L^{p}$-norm of $D u(x)$. Since $u$ is differentiable a.e. and since $H'$ is strictly increasing and $H$ is twice differentiable, we have $H''(r)>0$ on $(0, \infty)$ we have $\vert D u(x) \vert = H'(d(x,T(x))$ holds almost everywhere. Thus:
\begin{align}
\int_{\Omega} \vert D u \vert^{q} dx &= \int_{\Omega} \vert H'(d(x,T(x))) \vert^{q} dx \\
&\leq \int_{X_{0}} \vert H'(d(x,T(x))) \vert^{q} dx + \int_{X_{1}} \vert H'(d(x,T(x))) \vert^{q} dx,
\end{align}
for $X_0 \subset \Omega$ and $X_1 \subset \Omega$ such that $\Omega \subset X_0 \cup X_1$. Now, we know that by the assumptions on $H$, there exists an $R_0>0$ such that for all $r \geq R_0$, $H'(r) /r^s < C$. Therefore, we fix $X_0 \subset \Omega$ to be the domain where $d(x,T(x)) \leq R_0$. We choose $X_1 \subset \Omega$ to be the domain where $d(x,T(x)) \geq R_0$. Thus,
\begin{align}
\int_{\Omega} \vert D u \vert^{q} dx &\leq \int_{X_{0}} \vert H'(R_0) \vert^{q} dx + C \int_{X_{1}} \vert d(x,T(x)) \vert^{sq} dx, \\
&\leq \vert \Omega \vert \vert H'(R_0) \vert^{q} + C\int_{\Omega} \vert d(x,T(x)) \vert^{sq} dx.
\end{align}
Choosing $q=p/s$, we then have the result:
\begin{equation}
\int_{\Omega} \vert D u \vert^{p/s} dx \leq \vert \Omega \vert \vert H'(R_0) \vert^{q} + \frac{C C' }{m_{\mu}}.
\end{equation}
Having done this, we then apply the Poincar\'{e}-Wirtinger inequality to bound the $L^{p/s}$-norm of $u$. Then, $u \in W^{1, p/s}(\overline{\Omega})$. Since $p/s>n$, we may use Morrey's inequality to show that $u$ is actually H\"{o}lder continuous, that is $u \in C^{1 - \frac{ns}{p}}(\overline{\Omega})$.
\end{proof}

\subsection{Local H\"{o}lder Regularity When Both the Source and Target Measures Have Unbounded Support}

We can establish explicit local H\"{o}lder bounds in some cases when the source domain is unbounded and for costs satisfying the assumptions in Proposition~\ref{prop:mubounded}.

\begin{proposition}
For $\vert x \vert$ large enough, let the source measure be bounded away from zero and satisfy $C \vert x \vert^{-\beta} dx \leq d\mu$ for some exponent $\beta \geq n$ and some constant $C>0$. Let the target measure have finite $p$th moment, where $p>n$. Let the cost function satisfy the hypotheses of Proposition~\ref{prop:mubounded}. Let $u$ be the unique Brenier potential satisfing $u(0) = 0$. Then,
\begin{equation}
\Vert u \Vert_{C^{0, 1 - \frac{n}{p}}(B_{r}(0)) } \leq C(n, p, M_{p}) (\max \{ \vert x \vert, \vert y \vert \} +1)^{\beta / p}.
\end{equation}
\end{proposition}

\begin{proof}
Let $u(0) = 0$ and let $\psi_{r} = u + C_{r}$ satisfy $\int_{B_{r}(0)} \psi_{r}dx = 0$. We then provide H\"{o}lder bounds on $\psi_{r}$ which then imply H\"{o}lder bounds on $u$ by a constant shift. For the rest of the proof, we drop the subscript $r$ from $\psi_{r}$.

%Since this is true for any compact set $K \subset \mathbb{R}^n$, we conclude that $\psi$ is locally H\"{o}lder continuous. One issue is that we have to define $\psi$ as the potential function satisfying $\int_{K} \psi dx = 0$ in order to use the Poincar\'{e}-Wirtinger inequality. This represents a shift, which can be controlled. Suppose we define $\phi$ as satisfying $\phi(0) = 0$, then $\vert \psi(0)  \vert \leq C_{\psi} (2 r)^{\alpha}$ and this can be used to show:
%\begin{equation}
%\vert \phi(x) - \phi(y) \vert = \vert \psi_{R} - \psi_{R}(y) \vert \leq C_{\psi_{R}} \vert x - y \vert^{\alpha},
%\end{equation}
By the assumption on the measure $\mu$, there exists an $R_0>0$ such that for all $\vert x \vert \geq R_0$, we have $d\mu \geq C \vert x \vert^{-\beta}dx$. Thus, let $r \geq R_0$. Since $\psi$ is Lipschitz, $\nabla \psi$ is defined $\mu$-almost everywhere. Thus, we have:
\begin{align}
M_{p} r^{\beta} &\geq r^{\beta} \int_{\Omega '} \vert y \vert^{p} d\nu(y) \\
&\geq r^{\beta} \int_{T(B_{r}(0) \setminus B_{R_{0}}(0))} \vert y \vert^{p} d\nu(y) \\
&= r^{\beta} \int_{B_{r}(0) \setminus B_{R_{0}}(0)} \vert D \psi(x) \vert^{p} d\mu(x) \\
&\geq \int_{B_{r}(0) \setminus B_{R_{0}}(0)} \vert D \psi(x) \vert^{p} dx.
\end{align}
Therefore,
\begin{align}
\int_{B_{r}(0)} \vert D \psi(x) \vert^{p} dx &= \int_{B_{r}(0) \setminus B_{R_{0}}(0)} \vert D \psi(x) \vert^{p} dx + \int_{B_{R_{0}}(0)}\vert D \psi(x) \vert^{p} dx \\
&\leq M_{p} r^{\beta} + \int_{B_{R_{0}}(0)}\vert D \psi(x) \vert^{p} dx,
\end{align}
and the second term can be estimated using the tools from Proposition~\ref{prop:mubounded}. This can then be used to show that $\psi \in W^{1,p}(B_{r}(0))$ in the following way. Let $\psi_{\epsilon}$ be $\psi$ convolved with the standard mollifier. On $\overline{B_{r}(x)}$ we have that $\psi_{\epsilon} \rightarrow \psi$ uniformly. Additionally, by Theorem 24.5 of Rockafellar~\cite{rockafellar}, we have that $D \psi_{\epsilon} \rightarrow D \psi$ almost everywhere. Therefore, $D \psi_{\epsilon}$ converges in $L^p$ to $D \psi$. Since $\psi_{\epsilon} \in C^{\infty}$, we may apply the Poincar\'{e} inequality (see, for example Theorem 4.9 in Evans and Gariepy~\cite{evansgariepy}) to show therefore that $\psi_{\epsilon}$ is a Cauchy sequence in $L^{p}(B_{r}(0))$. This then shows that $\psi \in W^{1,p}(B_{r}(0))$.

%Using Theorem 4.9 from Evans and Gariepy~\cite{evansgariepy}, for each $f \in W^{1,p}(B_{r}(0))$, we have:
%\begin{equation}
%\left( \frac{1}{\vert B_{r}(0) \vert} \int_{B_{r}(0)} \vert f - \tilde{f} \vert^{p^{*}} dy  \right)^{\frac{1}{p^{*}}} \leq C(p, n) r \left( \frac{1}{\vert B_{r}(0) \vert} \int_{B_{r}(x)} \vert D f \vert^{p} dy \right)^{\frac{1}{p}},
%\end{equation}
%where $p^{*} = np/(n - p)>p$ and $\tilde{f} = \int_{B_{r}(0)} fdx / \vert B_{r}(0) \vert$.

%On a compact set, since $\psi_{\epsilon} \rightarrow \psi$ uniformly. Therefore, for any $\delta>0$ we can find an $\epsilon_{0}>0$ such that for all $\epsilon < \epsilon_{0}$, we have that $\Vert \psi_{\epsilon} - \psi \Vert_{L^{\infty}(\overline{B_{r}(0)})} < \delta$ and $\delta \rightarrow 0$ as $\epsilon \rightarrow 0$. Define a sequence $\{ \epsilon_{k} \}$ and therefore, applying the above inequality, we have:

%\begin{equation}
%\left( \frac{1}{\vert B_{r}(0) \vert} \int_{B_{r}(0)} \vert \psi_{\epsilon_{k}} - \psi_{\epsilon_{l}} - \tilde{\psi}_{\epsilon_{k}} + \tilde{\psi}_{\epsilon_{l}} \vert^{p^{*}} dy  \right)^{\frac{1}{p^{*}}} \leq C(p, n) r \left( \frac{1}{\vert B_{r}(x) \vert} \int_{B_{r}(x)} \vert D \psi_{\epsilon_{k}} - D \psi_{\epsilon_{l}} \vert^{p} dy \right)^{\frac{1}{p}}.
%\end{equation}
%Since $\delta \rightarrow 0$ as $\epsilon \rightarrow 0$ and $D \phi_{\epsilon}$ converges in $L^{p}(B_{r}(0))$, we see that $\{\psi_{\epsilon_{k}}\}$ defines a Cauchy sequence in $L^{p}(B_{r}(0))$. Therefore, $\psi_{\epsilon} \rightarrow \phi \in L^{p}(B_{r}(0))$. This establishes that $\psi \in W^{1, p}(B_{r}(0))$.

Then, we have the following estimate from Theorem 4.10 in Evans and Gariepy in order to extract the H\"{o}lder constants:
\begin{equation}
\vert \psi(x) - \psi(y) \vert \leq C(n, p) \Vert D \psi \Vert_{L^{p}(B_{r}(0))}  r^{1 - \frac{n}{p}},
\end{equation}
for all $x, y \in B_{r}(0)$. It can be clearly seen that the above argument can be generalized to yield the following:
\begin{equation}
\vert u(y) - u(z) \vert \leq C(n, p) \Vert D u \Vert_{L^{p}(B_{r}(x))}  r^{1 - \frac{n}{p}},
\end{equation}
for all $y, z \in B_{r}(x)$. We get the H\"{o}lder bounds by choosing $x, y, z, r$ such that $x \neq y$ and $y \in \partial B_{r}(x)$ and $z \in \partial B_{r}(x)$. Thus, we have:
\begin{equation}
\frac{\vert u(x) - u(y)}{\vert x - y \vert^{1- \frac{n}{p}}} \vert \leq C(n, p, M_{p}) (\max \{\vert x \vert, \vert y \vert \}^{\beta} + 1),
\end{equation}
for any $x, y \in \Omega$.
\end{proof}

\subsection{Global H\"{o}lder Regularity}

We cannot expect the potential function to be H\"{o}lder continuous globally when the source measure has unbounded support. In fact, the Brenier potential is not globally H\"{o}lder continuous for any unbounded convex source distributions when we have the quadratic cost. For the more general cost function $c(x,y) = h(\vert x - y\vert)$ the result is more subtle. Sometimes you have global H\"{o}lder regularity and sometimes not. %Not sure how to show this generically, but we can demonstrate the falseness of this claim for radially symmetric measures quite generically.

\begin{proposition}
Let $c(x,y) = \frac{1}{2}d(x,y)^2$. Then, for source and target measures supported on $\mathbb{R}^n$, $\Omega$ contains a half-line, the source measure not giving mass to sets smaller than countably Hausdorff-$n-1$ rectifiable sets, the potential function is not globally H\"{o}lder continuous.
\end{proposition}
\begin{proof}
We prove via contradiction by assuming that the potential function $u$ is H\"{o}lder continuous. Without loss of generality, we assume $0 \in \Omega '$. Then, by shifting the problem, we can assert the result generally.

Since $0 \in \Omega '$, there exists an $\epsilon>0$ such that $B_{\epsilon}(0) \subset \Omega '$. Since $\Omega$ contains a half-line, there exists a point $z \in \Omega$ such that $kz \in \Omega$ for all $k \geq 1$. Furthermore, by the Brenier-McCann theorem, there exists a point of differentiability of $u$ which we call $x \in \Omega$ such that $\nabla u(x) \in B_{\epsilon}(x_0) \setminus \{ x_0\}$. We can choose $x$ such that there exists a uniform constant $\rho>0$ such that:
\begin{equation}
\rho \vert \nabla u(x) \vert \vert kz - x \vert \leq \nabla u(x) \cdot (kz - x),
\end{equation}
for all $k \geq 1$. By the convexity of $u$, we have:
\begin{align}
\nabla u(x) \cdot (kz - x) \leq u(kz) - u(x) \leq \vert u(kz) - u(x) \vert.
\end{align}
Therefore, since $u$ is assumed to be H\"{o}lder continuous, we have that there exists a constant $C>0$ and an exponent $\alpha \in (0,1)$ such that:
\begin{equation}
\rho \vert \nabla u (x) \vert \vert kz - x \vert \leq C \vert kz - x \vert^{\alpha}.
\end{equation}
This then implies that:
\begin{equation}
\vert kz - x \vert^{1 - \alpha} \leq \frac{C}{\rho \vert \nabla u(x) \vert}.
\end{equation}
Thus, taking $k$ large enough furnishes the contradiction.
\end{proof}

We can also derive a contradiction for the more general cost case also in the radially symmetric case.
\begin{proposition}
Let the cost function be the quadratic cost $c(x,y) = h(\vert x - y \vert)$ and let $h'(r) \geq 1$ for all $r \geq r_0>0$. Then, it is possible to find a case where the  potential function $u$ is not globally H\"{o}lder continuous.
\end{proposition}
\begin{proof}
Let $f(x) = 1$ for $\vert x \vert \leq 1$ and $f(x) = \vert x \vert^{- \beta}$ for $\vert x \vert \geq 1$, for $\beta > n$. Let $d\mu(x) \sim f(x) dx$. By taking $\beta$ close enough to $n$, the integral $\int_{\mathbb{R}^n} f(x)dx$ can be made as large as possible. Define $M$ to be the constant such that $d\mu(x) = \frac{1}{M} f(x)dx$. Again, we can assume $M$ to be as large as we desire, by choosing $\beta$ closer and closer to $n$. Then,
\begin{align}
F(\vert x \vert) &:= \frac{\vert \mathbb{S}^{n-1} \vert}{M} \int_{0}^{\vert x \vert} \tilde{f}(t) t^{n-1}dt \\
&= 1 - \frac{n}{\alpha} \vert x \vert^{n - \alpha}.
\end{align}
Likewise, choosing the target density $g$ to be the same as $f$ with the choice $\alpha = 2n$, we see:
\begin{align}
G(\vert x \vert) &= 1 - \frac{1}{2} \vert x \vert^{-n}.
\end{align}

Since $\vert T(x) \vert = G^{-1} \circ F(\vert x \vert)$ by Theorem 11 of Turnquist~\cite{pointwise}, we have:
\begin{align}
\vert T(x) \vert = \left( \frac{2n}{\alpha} \right)^{-1/n} \vert x \vert^{\frac{\alpha - n}{n}}.
\end{align}
Choosing $\alpha > 2n$, we see that $\vert T(x) \vert $ is asymptotically larger than $\vert x \vert$ as $x$ gets large. Again, referring to Theorem 11 in Turnquist~\cite{pointwise}, we have, letting $C$ be the H\"{o}lder constant of $u$:
\begin{align}
\left\vert \vert x - T(x) \vert - \vert y - T(y) \vert \right\vert &= \left\vert \int^{\vert y - T(y) \vert}_{\vert x - T(x) \vert} dr \right\vert \\
&\leq \left\vert \int^{\vert y - T(y) \vert}_{\vert x - T(x) \vert} h'(r)dr \right\vert \\
&= \vert u(x) - u(y) \vert \\
&\leq C\vert x - y \vert^{\alpha}.
\end{align}
By the choice of $\vert x \vert, \vert y \vert$ large enough and choosing $y = \gamma x$ for some fixed $\gamma > 1$ leads to a contradiction.
\end{proof}

\begin{remark}
In contrast with the case of the quadratic cost, it is possible in the case of the general cost function $c(x,y) = h(\vert x - y \vert)$ to be globally H\"{o}lder continuous. This is easily furnished with the trivial example where the source and target measures are identical and we have $T(x) = x$. In this case, $u$ is a constant function and therefore globally H\"{o}lder continuous. Thus, we are left with the conclusion that there are cases where the potential function is globally H\"{o}lder and also cases where it is not globally H\"{o}lder continuous.
\end{remark}

\subsection{Local H\"{o}lder Bounds Become Local Lipschitz Bounds}\label{sec:HolderLipschitz}

For computational purposes, we must translate H\"{o}lder bounds, or local H\"{o}lder bounds into local Lipschitz bounds. It is generically untrue that locally H\"{o}lder continuous functions are locally Lipschitz. However, it is true for the semi-convex potential functions which are related to a transport map.
\begin{proposition}
Locally H\"{o}lder potential functions resulting from an optimal transport problem are locally Lipschitz. In fact, suppose that
\begin{equation}
\vert u(x) - u(y) \vert \leq R(\max \{\vert x \vert, \vert y \vert \}) \vert x - y \vert^{\alpha},
\end{equation}
for some increasing function $R$ and for $0<\alpha<1$. Then, there exists a constant $C_0>0$ such that:
\begin{align}
\vert \nabla u(x) \vert \leq C_{0} \left(1+ \vert x \vert^2 + R(\vert x \vert+1, 0) \vert x \vert^{\alpha} \right),
\end{align}
for each point of differentiability $x \in \Omega$ of the potential function $u$.
\end{proposition}
\begin{proof}
First, we note that potential functions are $c$-convex, therefore semi-convex and consequently differentiable almost everywhere. Using a generalization of Lemma 47 of Turnquist~\cite{pointwise}, we have that at points of differentiability, the gradient will be bounded at each point $x \in \Omega$. By the continuity of $c$-subdifferentials, we have that the potential function is locally Lipschitz.

Our local H\"{o}lder bounds can be translated into local Lipschitz bounds, surprisingly, again due to the semi-convexity property of potential functions. Let $f$ be locally H\"{o}lder continuous function satisfying $f(0) = 0$. Then, we have a global bound of the type:
\begin{equation}\label{eq:globalbound}
\vert f(x) \vert \leq R_{f}(\vert x \vert, 0) \vert x  \vert^{\alpha}.
\end{equation}
Since $u$ is semi-convex, locally there exists a constant $C>0$ such that $v(x) := C\vert x \vert^2 + u(x)$ is convex. Then, by Inequality~\eqref{eq:globalbound} and the convexity of $v$, letting $x$ be a point of differentiability of $u$, and letting $\Delta x \in \mathbb{R}^n$ be such that $x + \Delta x \in \Omega$ and for $\Delta x$ small and by the convexity of $v$:
\begin{equation}
\nabla v(x) \cdot \Delta x + v(x) \leq v(x + \Delta x) \leq R_{u}(\vert x + \Delta x \vert, 0) \vert x + \Delta x \vert^{\alpha} + C \vert x + \Delta x \vert^2.
\end{equation}
At the same time, for any $\epsilon>0$, there exists a $\Delta x$ such that $\nabla v(x) \cdot \Delta x = \vert \nabla v(x) \vert \vert \Delta x \vert(1- \epsilon)$. Therefore,
\begin{equation}
\nabla v(x) \cdot \Delta x + v(x)  \geq \vert \nabla v(x) \vert \vert \Delta x \vert(1- \epsilon) - R_{u}(\vert x \vert, 0) \vert x \vert^{\alpha} - C \vert x \vert^2.
\end{equation}

%Let $x \in \Omega$ be a point of differentiability of $v$. Then, there exists a $\Delta x \in \mathbb{R}^n$ which is parallel or anti-parallel with $\nabla v(x)$ such that $\vert v(x + \rho \Delta x) \vert \geq \vert \nabla v(x) \vert$ for any $\rho>0$ such that $x + \rho \Delta x$ is a point of differentiability of $v$, that is the magnitude of the gradient must increase along certain rays, due the concavity property of the function $v$ along that ray. Thus, what we require is that the function $v$ cannot have a gradient whose magnitude is too large, or else it may escape the bounds given in Inequality~\eqref{eq:globalbound}. A necessary condition, therefore, that we require is;
%\begin{multline}
%- C \vert x \vert^2 - R(\vert x \vert, 0) \vert x \vert^{\alpha} + \nabla v(x) \vert \Delta x \vert \leq  \\
%C\vert x + \Delta x \vert^2 + R(\vert x + \Delta x \vert, 0)\vert x + \Delta x \vert^{\alpha}.
%\end{multline}
Define $\gamma := \vert \Delta x \vert$. Then, we see that:
\begin{multline}
\vert \nabla v(x) \vert \\
\leq \frac{C \vert x \vert^2 + R_{u}(\vert x \vert, 0) \vert x \vert^{\alpha} + C(\gamma + \vert x \vert)^2 + R_{u}(\vert x \vert + \gamma, 0)(1+ \gamma)^{\alpha}\vert x \vert^{\alpha}}{\gamma(1- \epsilon)},
\end{multline}
which yields:
\begin{align}
\vert \nabla u(x) \vert &\leq 2C \vert x \vert + \vert \nabla v(x) \vert \\
&\leq C_0 \left(1+ \vert x \vert^2 + R_{u}(\vert x \vert + \gamma, 0)\vert x \vert^{\alpha} \right),
\end{align}
for some constant $C_0>0$. We may take $\epsilon \rightarrow 0$ and w.l.o.g. $0\leq \alpha < \gamma<1 - \alpha$, where $\alpha>0$ is a fixed constant, we get:
\begin{align}
\vert \nabla u(x) \vert \leq C_{0} \left(1+ \vert x \vert^2 + R_{u}(\vert x \vert+1, 0) \vert x \vert^{\alpha} \right).
\end{align}
\end{proof}

\subsection{Carlier-Figalli-Santambrogio Result}

Interestingly, we have the following result from Carlier-Figalli-Santambrogio~\cite{CFS}, which concerns the quadratic cost and source and target measures that both have unbounded support.

\begin{proposition}
For unbounded supports for both source and target, densities of the form $f = V^{-n}$, $g = W^{-n}$ where $V, W \in C^{1, 1}_{\text{loc}}(\mathbb{R}^n$ and bounded below away from $0$. Assume that for some $p$, $V^{1/p}$ is Lipschitz and some extra conditions on $W$. Then, there exists a constant $C>0$, such that;
\begin{align}
\vert \nabla u(x) \vert = \vert T(x) \vert \leq C(1 + \vert x \vert).
\end{align}
\end{proposition}

\begin{remark}
It is possible, but beyond the desired scope of this paper, to extend these results to other cost functions.
\end{remark}

\subsection{Prescribed Jacobian Equations}

In this section, we only derive explicit bounds for the case where the target support is bounded. Given a generating function $G: \Omega \times \Omega ' \times \mathbb{R} \rightarrow \mathbb{R}$, we have that the potential function and its gradient can be solved almost everywhere by the following system of equations:
\begin{align}
G(x,Y,Z) &= p \\
G_{x}(x, Y, Z) &= u,
\end{align}
where $u$ denotes the potential function, $p$ its gradient, $Y$ the pushforward mapping and $Z$ an auxiliary dual function to $Y$. The difficulty in this case is that the gradient of the potential function $p$ clearly depends on not just the position $x$, the mapping $Y$, but also the function $Z$. Under the assumption that $G$ is invertible with respect to its third argument (the usual assumption is that $G$ is strictly increasing with respect to its third argument), we can assume that $Z$ can be solved in terms of $x, Y, u$. This assumption leads to $p = F(x, Y, u)$, for some function $F: \Omega \times \Omega ' \times \mathbb{R} \rightarrow \mathbb{R}^n$. In order to simplify things, we actually assume that the generating function $G$ is such that we may write $p = F(\xi, u)$, where $\xi$ is the distance between $x$ and $Y$.

\begin{proposition}
Suppose that $F$ is bounded with respect to its second argument. That is, there exists a constant $M>0$ such that $\vert F(z, y) - F(z, y') \vert \leq M$ for all $z \in [0, \infty)$ and $y, y' \in \mathbb{R}$. Suppose $x_{0} \in \Omega '$ we have:
\begin{equation}
\vert \nabla \phi(x) \vert \leq F(\vert x - x_{0} \vert + \text{diam}(\Omega '), 0) + M,
\end{equation}
that is $\vert \nabla \phi(x) \vert$ is bounded by a quantity proportional to how $F$ varies with respect to its first argument.
\end{proposition}
\begin{proof}
This case is very similar to the case of general cost functions for optimal transport above in Proposition~\ref{prop:gencosttargetbounded}.
\end{proof}

The situation is decidedly different if $F$ is globally Lipschitz with respect to its second argument. As ordinary differential equation theory tells us, being bounded by globally Lipschitz dependence on the function allows for the global existence of a solution, though at worst the growth rate is exponential. If the derivative is bounded above by the dependence on the function being merely locally Lipschitz, the Picard-Lindelh\"{o}f theory tells us that a solution exists locally, but may blow up in a finite distance. We employ these observations to produce the following bound.

\begin{proposition}
Let $x_0 \in \Omega$ and let $F$ be globally Lipschitz with respect to its second argument, $F(\xi, 0)$ bounded, $F$ increasing with respect to its first argument. Then, the potential function $u$ satisfies:
\begin{equation}
\vert \nabla u(x) \vert \leq \tilde{F} + L \left( e^{\sqrt{n}L \vert x \vert} (\phi(x_0) + \sqrt{n} \vert x \vert \tilde{F} e^{\sqrt{n} L \vert x \vert}) \right),
\end{equation}
where $\tilde{F} := F( \vert x \vert + \vert x_0 \vert + \Omega '), 0)$.
\end{proposition}

\begin{proof}
First, we write the proof in the case of $x_0 = 0$. The generalization can be done simply, but the notation is cumbersome so we omit it. In this case, since $F$ is increasing with respect to its first argument and the target support is compact, we have:
\begin{equation}
\vert \nabla u(x) \vert \leq F(\vert x \vert + \text{diam}(\Omega '), 0) + L\vert u(x) \vert,
\end{equation}
for some Lipschitz constant $L>0$. By the bound on the gradient, we can bound the magnitude of any directional derivative of $u$. We define $\Phi_{i} (z; \xi) := u(\xi_1, \dots, \xi_{i-1}, z, \xi_{i+1}, \dots, \xi_{n})$ for some $\xi \in \mathbb{R}^{n-1}$. Since the directional derivative is bounded by the gradient, we have:
\begin{equation}
\vert \Phi_{i}' (z; \xi) \vert \leq L \vert \Phi_{i}(z; \xi) \vert + g_{i}(z; \xi),
\end{equation}
where $g_{i}(z; \xi) := F \left( \sqrt{ \sum_{j \neq i} \vert \xi_{j} \vert^2 + \vert z \vert^2} + \text{diam}(\Omega '), 0 \right) $.
In this case, a Gr\"{o}nwall-type argument produces that:
\begin{equation}
\vert \Phi_{i} (z; \xi) \vert \leq Ce^{Lz} + \int_{0}^{z} g_{i}(y; \xi) e^{L(z-y)}dy,
\end{equation}
where we solve to find $C = u(\xi_1, \dots, \xi_{i-1}, 0, \xi_{i+1}, \dots, \xi_{n})$.

Now, we define the sequence $\{ z_k \}$, where $z_k \in \mathbb{R}^{n-1}$ via $z_{1} := (0, \dots, 0)$, $z_i := (x_1, \dots, x_{i-1}, 0, \dots, 0)$. Define $\mathcal{F}_{0}:= u(0)$ and $\mathcal{F}_{i}:= \int_{0}^{x_i} g_{i}(y; z_i) e^{L(x_i-y)}dy$ otherwise. Then, assuming $u(0)$ is finite, we define $\{ u_{k} \}$ where $u_{0} := u(0)$ and $u_{k} := u_{k-1} e^{Lx_{k}} + \mathcal{F}_{k}$. Notice that $u(x) \leq u_{n}$. Therefore, we get:
\begin{align}
u(x) &\leq \sum_{k=0}^{n} \mathcal{F}_{k} e^{L \sum_{j=1}^{n-k}x_{j}} \\
&\leq e^{\sqrt{n} L \vert x \vert} \sum_{k=0}^{n} \mathcal{F}_{k}.
\end{align}

Notice that for $k \geq 1$, we have that $\mathcal{F}_k \leq x_k \tilde{F} e^{L x_k}$, where $\tilde{F} := F( \vert x \vert + \text{diam}(\Omega '), 0)$. Therefore, we have:
\begin{equation}
u(x) \leq e^{\sqrt{n}L \vert x \vert} (u(0) + \sqrt{n} \vert x \vert \tilde{F} e^{\sqrt{n} L \vert x \vert}).
\end{equation}
Therefore,
\begin{equation}
\vert \nabla u(x) \vert \leq \tilde{F} + L \left( e^{\sqrt{n}L \vert x \vert} (u(0) + \sqrt{n} \vert x \vert \tilde{F} e^{\sqrt{n} L \vert x \vert}) \right).
\end{equation}
\end{proof}

\begin{remark}
The parallel beam reflector from Liu and Trudinger~\cite{LiuTrudinger} we have the natural condition $\vert Du \vert < 1$, where we solve the M-A equation. In fact, this case is true even for unbounded source and targets. This makes sense physically since parallel light goes vertically from a plane $P :=\mathbb{R}^n \times \{ 0 \}$ to a reflector $\mathcal{R}$ located at $(x,u(x))$, where $x \in \mathbb{R}^n$, whence light reflects back to the plane $P$ at some desired intensity pattern. Thus, the condition $\vert Du \vert<1$ is natural in the case that the source/target are bounded or not. The only time that $\vert Du \vert$ is strictly bounded below $1$ is when $\mu$ and $\nu$ both have compact supports.
\end{remark}
}

\end{document}